\documentclass[11pt, a4paper]{article}

\usepackage[a4paper, top=2.5cm, bottom=2.5cm, left=2cm, right=2cm]{geometry}

\usepackage{xcolor}
\usepackage{amsmath}
\usepackage{amssymb}
\usepackage{amsthm}
\usepackage{mathtools}
\usepackage{tikz}
\usetikzlibrary{fit, arrows.meta, positioning, calc}
\usepackage[hidelinks,hypertexnames=false]{hyperref}
\usepackage{colortbl}
\usepackage{xspace}
\usepackage{enumitem}

\setlist{itemsep=0.2em, topsep=0.2em, parsep=0pt}

\newcounter{modelnumber}
\renewcommand{\themodelnumber}{\Roman{modelnumber}}
\newcommand{\ModelNumberDef}[1]{%
	\refstepcounter{modelnumber}\label{#1}\textup{(\themodelnumber)}}
\newcommand{\ModelNumberRef}[1]{%
	\hyperref[#1]{\textup{(\ref*{#1})}}}
\newcommand{\OneBotMark}{\ModelNumberRef{model:one-bot}\xspace}
\newcommand{\OneBotMarkDef}{\ModelNumberDef{model:one-bot}\xspace}
\newcommand{\OneTopMark}{\ModelNumberRef{model:one-top}\xspace}
\newcommand{\OneTopMarkDef}{\ModelNumberDef{model:one-top}\xspace}
\newcommand{\OneIdMark}{\ModelNumberRef{model:one-id}\xspace}
\newcommand{\OneIdMarkDef}{\ModelNumberDef{model:one-id}\xspace}
\newcommand{\OneClMark}{\ModelNumberRef{model:one-cl}\xspace}
\newcommand{\OneClMarkDef}{\ModelNumberDef{model:one-cl}\xspace}
\newcommand{\TwoBotMark}{\ModelNumberRef{model:two-bot}\xspace}
\newcommand{\TwoBotMarkDef}{\ModelNumberDef{model:two-bot}\xspace}
\newcommand{\BranchMark}{\ModelNumberRef{model:branch}\xspace}
\newcommand{\BranchMarkDef}{\ModelNumberDef{model:branch}\xspace}

\newcommand{\jump}[1]{\ensuremath{[\![#1]\!]}}
\makeatletter
\newcommand{\dotminus}{\mathbin{\text{\@dotminus}}}
\newcommand{\@dotminus}{%
	\ooalign{\hidewidth\raise1ex\hbox{.}\hidewidth\cr$\m@th-$\cr}%
}
\makeatother

\newcommand{\DP}{\textnormal{DP}\xspace}
\newcommand{\EP}{\textnormal{EP}\xspace}
\newcommand{\NEP}{\textnormal{NEP}\xspace}
\newcommand{\HasDP}{\ensuremath{\mathrm{DP}^{\checkmark}}}
\newcommand{\NoDP}{\ensuremath{\mathrm{DP}^{\times}}}
\newcommand{\HasEP}{\ensuremath{\mathrm{EP}^{\checkmark}}}
\newcommand{\NoEP}{\ensuremath{\mathrm{EP}^{\times}}}
\newcommand{\HasNEP}{\ensuremath{\mathrm{NEP}^{\checkmark}}}
\newcommand{\NoNEP}{\ensuremath{\mathrm{NEP}^{\times}}}

\newcommand{\FirstDisjMath}{(\mathrm{ECQ}^{\top}\cap\mathrm{DNTC})}
\newcommand{\SecondDisjMath}{(\mathrm{An}\cap\mathrm{ECQ})}

\theoremstyle{plain}
\newtheorem{theorem}{Theorem}[section]
\newtheorem{lemma}[theorem]{Lemma}
\newtheorem{proposition}[theorem]{Proposition}
\newtheorem{corollary}[theorem]{Corollary}

\theoremstyle{definition}
\newtheorem{definition}[theorem]{Definition}

\theoremstyle{remark}
\newtheorem{remark}[theorem]{Remark}

\title{Disjunction and Existence Properties in Subminimal Predicate Logics and Their Arithmetic}
\author{Kaito Ichikura\\[3pt]
	\small Graduate School of Information Sciences, Tohoku University, Sendai, Japan\\
	\small Email: \href{mailto:ichikura.kaito.1998@gmail.com}{\nolinkurl{ichikura.kaito.1998@gmail.com}}}
\date{}
\hypersetup{
	pdftitle={Disjunction and Existence Properties in Subminimal Predicate Logics and Their Arithmetic},
	pdfauthor={Kaito Ichikura},
	pdfkeywords={subminimal logic, disjunction property, existence property, numerical existence property, Kleene slash, subminimal arithmetic}
}

\begin{document}
	\maketitle
	
	\begin{abstract}
		We show that, for a predicate logic $L$ extending the subminimal logic $\mathbf N$, the combination of the disjunction property (\DP) and the existence property (\EP) for $L$ neither determines nor is determined by whether its arithmetical extension has \DP for sentences and the numerical existence property (\NEP). The logic $\mathbf N$ extends the positive fragment of intuitionistic predicate logic with a primitive negation satisfying the congruence axiom $(\mathrm{N})\colon (A\leftrightarrow B)\to(\neg A\leftrightarrow\neg B)$, and $\mathbf{NA}^\mathit{PR}$ is its arithmetical extension including all primitive recursive function symbols. For pure predicate logics, there are four possible combinations of holding and failing for \DP and \EP. We construct all four combinations among extensions of $\mathbf N$ weaker than minimal predicate logic, as well as among extensions of $\mathbf N$ weaker than classical predicate logic. Moreover, the arithmetical extensions of these two families of logics coincide with minimal arithmetic and Peano arithmetic, respectively. In particular, we establish \DP for logics in which \EP fails by a new proof-theoretic method using a modified Kleene slash relation. On the arithmetical side, \NEP implies \DP in every extension of $\mathbf{NA}^\mathit{PR}$, and we prove that $\mathbf{NA}^\mathit{PR}$, minimal arithmetic, and Heyting arithmetic have both \DP and \NEP, whereas Peano arithmetic has neither.
	\end{abstract}
	
	
	\section{Introduction}\label{sec:introduction}
	
	In standard treatments of classical, intuitionistic and minimal logic, negation is defined from implication and the absurdity constant by $\neg A\coloneqq A\to\bot$. This approach, often called \textit{intuitionistic negation}, ties the behavior of negation to that of implication and absurdity. To isolate the properties of negation, subminimal logics were introduced by Vakarelov~\cite{vakarelov_2005} and further developed by Colacito, de Jongh and Vargas~\cite{subminimal} and by Niki~\cite{niki_2020}. In these logics negation is a primitive unary connective, called \textit{subminimal negation}, whose inferential power can be controlled more finely than that of intuitionistic negation.
	
	A hierarchy of logics weaker than minimal logic has been studied in this framework. We work over the logic $\mathbf N$, the positive fragment of intuitionistic predicate logic extended by the congruence axiom $(\mathrm N):$ $(A\leftrightarrow B)\to(\neg A\leftrightarrow\neg B)$ (cf.~\cite[p.~168]{subminimal} and \cite[p.~288]{ichikura}). The logic $\mathbf N$ proves neither the principle of explosion $(\mathrm{ECQ})$ (\textit{ex contradictione quodlibet}) nor absorption of negation $(\mathrm{An})$. Adapting the notion of super-intuitionistic predicate logic (cf.~Ono~\cite{ono_1987}), we consider super-$\mathbf N$ predicate logics. These logics have also been studied in the arithmetical setting: the arithmetic $\mathbf{NA}^\mathit{PR}$, whose language contains symbols for all primitive recursive functions and whose axioms include their defining equations and induction, was introduced and analyzed in~\cite{ichikura_ncl}.
	
	The disjunction property (\DP) and the existence property (\EP) are standard criteria of constructivity (cf.~\cite[p.~174]{van_dalen}). A logic $L$ has \DP if $\vdash_L A\lor B$ implies $\vdash_L A$ or $\vdash_L B$, and \EP if $\vdash_L\exists xA(x)$ implies $\vdash_L A(b)$ for some free variable $b$. For an arithmetical theory $T$, we use \DP for the same property restricted to sentences $A$ and $B$. In arithmetic, \EP is usually replaced by the numerical existence property (\NEP), also called explicit definability for numbers~\cite[\S3.5.6]{troelstra1988constructivism}: if $T\vdash\exists xA(x)$ for a sentence $\exists xA(x)$, then $T\vdash A(\overline n)$ for some numeral $\overline n$.
	
	For intermediate predicate logics, which lie between intuitionistic predicate logic $\mathbf{IQC}$ and classical predicate logic $\mathbf{CQC}$, \DP and \EP are independent: there are intermediate predicate logics with \DP but without \EP, and vice versa (Nakamura~\cite{Nakamura1983} and Suzuki~\cite[Theorem~3.1]{suzuki_2022}, respectively). The situation is different for the corresponding arithmetical theories. Over Heyting arithmetic $\mathbf{HA}$, disjunction can be defined using the existential quantifier. For a variable $x$ not occurring in $A$ or $B$, we have $\vdash_{\mathbf{HA}}(A\lor B)\leftrightarrow\exists x\bigl({(x=0\to A)}\land{(\neg(x=0)\to B)}\bigr)$.
	Consequently, in any extension of $\mathbf{HA}$, \NEP implies \DP. Conversely, Friedman~\cite{friedman_1975} proved that \DP implies \NEP for every recursively enumerable extension of $\mathbf{HA}$.
	
	The logic of constant domains $\mathbf{CD}$ is obtained from $\mathbf{IQC}$ by adding the schema $\forall x(A\lor B(x))\to(A\lor\forall xB(x))$, where $x$ does not occur in $A$.
	G{\"o}rnemann~\cite[\S9, item~2, pp.~260--261]{gornemann_1971} observed that $\mathbf{CD}$ has both \DP and \EP.
	Troelstra~\cite[\S1.11.3, p.~92]{troelstra_1993} showed that adding the same schema to $\mathbf{HA}$ yields Peano arithmetic. The resulting theory lacks \DP for sentences and hence, by the implication from \NEP to \DP, also lacks \NEP.
	
	This example motivates three questions about the disjunction and existence properties in super-$\mathbf N$ predicate logics and their arithmetics.
	\begin{enumerate}[label=\textup{(\roman*)}]
		\item Which super-$\mathbf N$ predicate logics have \DP and \EP?
		\item Which arithmetics over super-$\mathbf N$ predicate logics have \DP and \NEP?
		\item How can the status of \DP change when passing from a logic to its arithmetic, and how does \EP for the logic compare with \NEP for its arithmetic?
	\end{enumerate}
	In particular, if a super-$\mathbf N$ predicate logic separates \DP and \EP, does its arithmetic separate \DP and \NEP, or do the arithmetical axioms force a collapse into a standard arithmetic?
	
	In this paper, we establish several relationships between the constructivity properties of super-$\mathbf N$ predicate logics and those of the arithmetic over them. Sections~\ref{sec:basic_settings} and~\ref{sec:additional_axioms} introduce the logic $\mathbf N$ and its extensions. In Section~\ref{sec:models}, we introduce a topological semantics (cf.~\cite{rasiowa_sikorski}). In Section~\ref{sec:model_theoretic_failures}, we use this semantics to give counterexamples to \DP and to \EP for particular logics. Section~\ref{sec:proof_theoretic_establishments} proves \DP and \EP for other logics by a variant of Kleene's slash relation (cf.~\cite{kleene}, \cite[p.~42]{colacito2016minimal}, \cite[\S3.5.7]{troelstra1988constructivism}); these two sections address question~(i). Section~\ref{sec:strict_separations} proves strict inclusions among these logics. Section~\ref{sec:arithmetical_extensions} addresses questions~(ii) and~(iii). We recall from~\cite[Theorem~4.4]{ichikura_ncl} that disjunction is definable in $\mathbf{NA}^\mathit{PR}$, so that \NEP implies \DP in every extension of $\mathbf{NA}^\mathit{PR}$. We do not know whether \DP implies \NEP for every
	recursively enumerable extension of $\mathbf{NA}^\mathit{PR}$.
	We also show that adding a weak form of absorption of negation $(\mathrm{An}^{-})$, the principle of explosion $(\mathrm{ECQ})$, or double negation elimination $(\mathrm{DNE})$ to $\mathbf{NA}^\mathit{PR}$ yields minimal arithmetic $\mathbf{MA}^\mathit{PR}$, Heyting arithmetic $\mathbf{HA}^\mathit{PR}$, or Peano arithmetic $\mathbf{PA}^\mathit{PR}$, respectively. Finally, we observe that the constructivity properties of a super-$\mathbf N$ predicate logic do not determine those of its arithmetic.
	
	\section{The language and the logic \texorpdfstring{$\mathbf N$}{N}}\label{sec:basic_settings}
	
	This section introduces the language, the formation rules for formulae and the Hilbert-style system for $\mathbf N$. The language has no function symbols and no constant symbols.
	
	\begin{definition}[Language]\label{def:language}
		The language $\mathcal L$ consists of
		\begin{itemize}
			\item countably many free variables $a,b,c,\dots$, whose set is denoted by $\mathit{Var}$;
			\item countably many bound variables $x,y,z,\dots$;
			\item for each $n\ge0$, countably many $n$-ary predicate symbols $P^n_i$ $(i\in\mathbb N)$;
			\item the connectives $\land,\lor,\to,\neg$ and the quantifiers $\forall,\exists$.
		\end{itemize}
	\end{definition}
	
	\begin{definition}[Formulae]\label{def:wff}
		The well-formed formulae in the language $\mathcal L$ are defined inductively as follows:
		\begin{enumerate}
			\item If $P^n_i$ is an $n$-ary predicate symbol and $a_1,\dots,a_n$ are free variables, then $P^n_i(a_1,\dots,a_n)$ is a formula, called an atomic formula.
			\item If $A$ and $B$ are formulae, then so are $(A\land B)$, $(A\lor B)$, $(A\to B)$ and $(\neg A)$.
			\item If $A(a)$ is a formula, $a$ is a free variable and $x$ is a bound variable not occurring in $A(a)$, then $\forall xA(x)$ and $\exists xA(x)$ are formulae, where $A(x)$ is obtained from $A(a)$ by replacing every occurrence of $a$ with $x$. The variable $a$ need not occur in $A(a)$. In that case, both quantifiers are vacuous.
		\end{enumerate}
	\end{definition}
	
	In a quantified formula $\forall xA(x)$ or $\exists xA(x)$, we call
	$A(x)$ the \emph{matrix} of the displayed quantifier. The matrix
	need not be quantifier-free.
	
	\begin{remark}\label{rem:bound_variables}
		Every occurrence of a bound variable in a formula is bound by a quantifier, and expressions such as $\forall aA$ or $\exists aA$ with a free variable $a$ are not formulae. We write $A\leftrightarrow B$ for $(A\to B)\land(B\to A)$, and omit parentheses when no ambiguity arises. We use $\equiv$ for syntactic identity of formulae.
	\end{remark}
	
	\begin{definition}[Open and Closed Formulae]\label{def:open_closed_formulae}
		For a formula $F$, let $\operatorname{FV}(F)$ be the set of free variables occurring in $F$ and $\operatorname{BV}(F)$ the set of bound-variable symbols occurring in $F$. For a set $\Gamma$ of formulae, let $\operatorname{FV}(\Gamma)\coloneqq\bigcup_{D\in\Gamma}\operatorname{FV}(D)$. A formula $F$ is \emph{closed}, or a \emph{sentence}, if $\operatorname{FV}(F)=\emptyset$, and \emph{open} if $\operatorname{FV}(F)\neq\emptyset$.
	\end{definition}
	
	\begin{definition}[Axioms and Inference Rules for $\mathbf{N}$]\label{def:foundational_axioms}
		The Hilbert-style system for $\mathbf{N}$ extends the positive fragment of intuitionistic predicate logic with the congruence axiom $(\mathrm N)$ for negation (cf. \cite[p.~168]{subminimal} and \cite[p.~288]{ichikura}). Its inference rules are \textit{Modus Ponens} and \textit{Generalization}. Let $A, B, C$ be well-formed formulae. 
		
		\noindent\textbf{Axiom Schemata:}
		\begin{itemize}
			\item ($\mathrm{A1}$) $A\to(B\to A)$ \qquad ($\mathrm{A2}$) $(A\to(B\to C))\to((A\to B)\to(A\to C))$
			\item ($\mathrm{A3}$) $A\to(B\to(A\land B))$ \qquad ($\mathrm{A4}$) $(A\land B)\to A$ \qquad ($\mathrm{A5}$) $(A\land B)\to B$
			\item ($\mathrm{A6}$) $A\to(A\lor B)$ \qquad ($\mathrm{A7}$) $B\to(A\lor B)$ \qquad ($\mathrm{A8}$) $(A\to C)\to((B\to C)\to((A\lor B)\to C))$
			\item ($\mathrm{Q1}$) $\forall xA(x)\to A(a)$ \qquad ($\mathrm{Q2}$) $\forall x(B\to A(x))\to(B\to\forall xA(x))$
			\item ($\mathrm{Q3}$) $A(a)\to\exists xA(x)$ \qquad ($\mathrm{Q4}$) $\forall x(A(x)\to B)\to(\exists xA(x)\to B)$
			\item ($\mathrm{N}$) $(A\leftrightarrow B)\to(\neg A\leftrightarrow\neg B)$
		\end{itemize}
		In ($\mathrm{Q1}$) and ($\mathrm{Q3}$), $\forall xA(x)$ and $\exists xA(x)$ are formed from a formula $A(c)$ as in Definition~\ref{def:wff}(3), and $A(a)$ is obtained from $A(c)$ by replacing every occurrence of $c$ by $a$; the variable $a$ may already occur in $A(c)$.
		In ($\mathrm{Q2}$) and ($\mathrm{Q4}$), the free variable bound by the displayed $\forall x$ does not occur in $B$.
		
		\noindent\textbf{Deductions and Inference Rules:}
		Let $\Gamma$ be a set of formulae. A finite sequence $(F_1,\Delta_1)$, \dots, $(F_m,\Delta_m)$, where each $\Delta_i$ is a finite subset of $\Gamma$, is a \emph{deduction} (or \emph{proof}) of $A$ from $\Gamma$ if $F_m\equiv A$ and each line $(F_i,\Delta_i)$ is obtained by one of the following rules:
		\begin{enumerate}
			\item \textbf{Axiom Introduction}: $F_i$ is an axiom instance and $\Delta_i=\emptyset$.
			\item \textbf{Premise Introduction}: $F_i\in\Gamma$ and $\Delta_i=\{F_i\}$.
			\item \textbf{Modus Ponens (MP)}: $F_j\equiv F_l\to F_i$ for $j,l<i$, and $\Delta_i=\Delta_j\cup\Delta_l$.
			\item \textbf{Generalization (Gen).} Suppose that $j<i$ and $F_j\equiv C$.
			Choose a free variable $a$ with $a\notin \operatorname{FV}(\Delta_j)$ and a bound variable $x$ not occurring in $C$.
			Then $F_i\equiv\forall x\,C[x/a]$ and $\Delta_i=\Delta_j$, where $C[x/a]$ is the matrix obtained by replacing every free occurrence of $a$ in $C$ by $x$.
		\end{enumerate}
		The set $\Delta_i\subseteq\Gamma$, called the \emph{dependency set} of line~$i$, records the premises used in deriving $F_i$. Thus the side condition of (Gen) concerns only those premises. In particular, if $\Gamma=\emptyset$, then $\Delta_i=\emptyset$ for every $i$. If there is a deduction of $A$ from $\Gamma$, then $A$ is \emph{provable} from $\Gamma$, written $\Gamma\vdash_{\mathbf N}A$; we write $\vdash_{\mathbf N}A$ for $\emptyset\vdash_{\mathbf N}A$.
		
	\end{definition}
	
	\section{Extensions of \texorpdfstring{$\mathbf N$}{N}}\label{sec:additional_axioms}
	
	This section defines super-$\mathbf N$ predicate logics and the extensions of $\mathbf N$ studied in this paper; some of them are predicate versions of the propositional logics in~\cite{ichikura}. We first define substitution for predicate symbols, adapting Church's simultaneous substitution~\cite{church} to the language with separate free and bound variables.
	
	\begin{definition}[Substitution for Predicate Symbols]\label{def:substitution_predicate}
		A \emph{semi-term} is a free or bound variable. For a tuple $\vec a=(a_1,\dots,a_n)$ of distinct free variables, a tuple $\vec t=(t_1,\dots,t_n)$ of semi-terms and a formula $B$ with $\{\vec t\}\cap \operatorname{BV}(B)=\emptyset$, $B^{(\vec t/\vec a)}$ denotes the expression obtained from $B$ by replacing every occurrence of $a_j$ with $t_j$ simultaneously $(1\le j\le n)$.
		
		Let $A$ and $B$ be formulae, $P^m_i$ an $m$-ary predicate symbol and $\vec u$ an $m$-tuple of distinct free variables. We say that $B$ is \emph{substitutable} for $P^m_i$ in $A$ with respect to $\vec u$, written $\operatorname{Sbtl}(A,B,P^m_i,\vec u)$, if
		\[
		\text{(S1) }\operatorname{FV}(A)\cap\{\vec u\}=\emptyset,\qquad
		\text{(S2) }\operatorname{FV}(A)\cap \operatorname{FV}(B)=\emptyset,\qquad
		\text{(S3) }\operatorname{BV}(A)\cap \operatorname{BV}(B)=\emptyset.
		\]
		In this case, $\widetilde{S}_{B}^{P_i^m(\vec u)}A|$ denotes the formula obtained from $A$ by replacing each occurrence of an atomic subformula $P^m_i(\vec t)$, where $\vec t$ is the $m$-tuple of semi-terms at that occurrence, with $B^{(\vec t/\vec u)}$.
	\end{definition}
	
	\begin{remark}		
		Since free variables are never bound variables, (S3) guarantees that every tuple $\vec t$ of semi-terms occurring in $A$ satisfies $\{\vec t\}\cap \operatorname{BV}(B)=\emptyset$; thus $B^{(\vec t/\vec u)}$ is defined and no quantifier in $B$ captures an argument of $P_i^m$.
	\end{remark}
	
	We adapt Ono's definition of super-intuitionistic predicate logics (cf. \cite{ono_1987}) to our base logic $\mathbf N$.
	
	\begin{definition}[Super-$\mathbf{N}$ Predicate Logics]\label{def:super_n_logic}
		A set $L$ of formulae is a \emph{super-$\mathbf N$ predicate logic} if
		\begin{enumerate}
			\item $L$ contains every formula provable in $\mathbf N$;
			\item $L$ is closed under (MP) and (Gen);
			\item if $A\in L$, $B$ is a formula and $\operatorname{Sbtl}(A,B,P^m_i,\vec u)$, then $\widetilde{S}_{B}^{P_i^m(\vec u)}A|\in L$.
		\end{enumerate}
		We identify $\mathbf N$ with the set of formulae provable in it. With this identification, $\mathbf N$ is the least super-$\mathbf N$ predicate logic under inclusion. For a super-$\mathbf N$ predicate logic $L$, $\Gamma\vdash_L A$ means that there is a deduction of $A$ from $\Gamma$ in the sense of Definition~\ref{def:foundational_axioms} in which every member of $L$ may also be used as an axiom line; thus $\vdash_L A$ if and only if $A\in L$.
	\end{definition}
	
	\begin{theorem}[Deduction Theorem]\label{thm:deduction}
		Let $L$ be a super-$\mathbf N$ predicate logic and $\Gamma$ a set of formulae. For all formulae $A$ and $B$, $\Gamma\cup\{A\}\vdash_L B$ if and only if $\Gamma\vdash_L A\to B$.
	\end{theorem}
	
	\begin{proof}		
		The implication from right to left follows by (MP). For the converse, fix a deduction $(F_1,\Delta_1)$, \dots, $(F_m,\Delta_m)$ of $B$ from $\Gamma\cup\{A\}$. We show $\Delta_i\setminus\{A\}\vdash_L A\to F_i$ by induction on $i$.
		\begin{enumerate}[label=\textup{(\roman*)},leftmargin=*,itemsep=0.45em]
			\item \emph{Axiom or premise.} Assume that $F_i$ is an axiom or $F_i\in\Gamma\cup\{A\}$. If $F_i\equiv A$, use $\vdash_{\mathbf N}A\to A$. Otherwise $\Delta_i\setminus\{A\}\vdash_L F_i$, and ($\mathrm{A1}$) gives $A\to F_i$.
			\item \emph{(MP).} If $F_j\equiv(F_k\to F_i)$, where $F_j$ and $F_k$ both precede $F_i$, the induction hypothesis gives $A\to(F_k\to F_i)$ and $A\to F_k$ from $\Delta_j\setminus\{A\}$ and $\Delta_k\setminus\{A\}$, whose union is $\Delta_i\setminus\{A\}$; ($\mathrm{A2}$) gives $A\to F_i$.
			\item \emph{(Gen).} Suppose $F_i\equiv\forall xG(x)$ is obtained from $F_j\equiv G(a)$, where $a\notin \operatorname{FV}(\Delta_j)$ and $\Delta_i=\Delta_j$.
			\begin{itemize}[itemsep=0.2em]
				\item If $A\in\Delta_i$, then $a\notin \operatorname{FV}(A)$. By the induction hypothesis, $\Delta_i\setminus\{A\}\vdash_L A\to G(a)$. Choose a bound variable $y$, distinct from $x$, occurring neither in $A$ nor in $G(a)$. Since $a\notin \operatorname{FV}(\Delta_i\setminus\{A\})$, (Gen) gives $\forall y(A\to G(y))$, and ($\mathrm{Q2}$) gives $A\to\forall yG(y)$. Since $\vdash_{\mathbf N}\forall yG(y)\to\forall xG(x)$ by ($\mathrm{Q1}$), (Gen) and ($\mathrm{Q2}$), we obtain $A\to\forall xG(x)$.
				\item If $A\notin\Delta_i$, then the lines on which $G(a)$ depends form a deduction from $\Delta_i$, so (Gen) gives $\Delta_i\vdash_L\forall xG(x)$, and ($\mathrm{A1}$) gives $A\to\forall xG(x)$.
			\end{itemize}
		\end{enumerate}
		For $i=m$ we obtain $\Gamma\vdash_L A\to B$, since $\Delta_m\setminus\{A\}\subseteq\Gamma$.
	\end{proof}
	
	For $\sigma\colon\mathit{Var}\to\mathit{Var}$ and a formula $A$, $A^\sigma$ denotes the formula obtained from $A$ by replacing every free variable $a$ with $\sigma(a)$ simultaneously.
	
	\begin{lemma}\label{lem:theorem_substitution}
		Let $L$ be a super-$\mathbf N$ predicate logic. If $\vdash_L A$, then
		$\vdash_L A^\sigma$ for every $\sigma\colon\mathit{Var}\to\mathit{Var}$.
	\end{lemma}
	\begin{proof}
		Let $a_1,\dots,a_n$ be the distinct free variables of $A$, and put
		$b_j\coloneqq\sigma(a_j)$. Thus $A^\sigma\equiv A^{(\vec b/\vec a)}$,
		where the substitution is simultaneous. If $n=0$, then $A^\sigma\equiv A$.
		
		First observe that $\vdash_L H$ implies $\vdash_L H^{(b/a)}$ for any free variables $a,b$.
		Choose a bound variable $x$ not occurring in $H$, and let $K(x)$ be obtained from $H$
		by replacing every occurrence of $a$ by $x$. Since the deduction has no premises,
		(Gen) gives $\vdash_L\forall xK(x)$. Applying (MP) to this theorem and the ($\mathrm{Q1}$) instance
		$\forall xK(x)\to H^{(b/a)}$ gives $\vdash_L H^{(b/a)}$.
		
		Choose pairwise distinct free variables $c_1,\dots,c_n$ outside
		$\operatorname{FV}(A)\cup\{b_1,\dots,b_n\}$. Starting from $\vdash_L A$, proceed in two stages.
		\begin{enumerate}[label=\textup{(\roman*)},leftmargin=*]
			\item For $j=1,\dots,n$ in that order, substitute $c_j$ for $a_j$ by the
			one-variable argument above. Since the $c_j$ are fresh and distinct,
			each $c_j$ occurs precisely where $a_j$ occurred in $A$.
			This gives $\vdash_L A^{(\vec c/\vec a)}$.
			\item For $j=1,\dots,n$ in that order, substitute $b_j$ for $c_j$ by
			the same argument. No $b_j$ is among the $c_k$, so later substitutions
			leave each introduced $b_j$ in place, even if two of the $b_j$ coincide.
			The resulting theorem is $\vdash_L A^{(\vec b/\vec a)}$, that is,
			$\vdash_L A^\sigma$.
		\end{enumerate}
	\end{proof}
	
	\begin{remark}[Sequential substitution]\label{rem:sequential_substitution}
		Each use of (Gen) followed by instantiation via ($\mathrm{Q1}$) and (MP) substitutes for one free variable.
		If some $b_j$ is also one of the $a_k$, a later substitution for $a_k$ could replace the newly introduced $b_j$.
		By first replacing each $a_j$ with its own fresh variable $c_j$, we can then substitute $b_j$ at precisely the original occurrences of $a_j$.
		Since no $b_j$ is among the $c_k$, each $b_j$ stays in place throughout the remaining substitutions.
	\end{remark}
	
	We define the following axiom schemata representing various non-standard negation properties to extend the logic $\mathbf{N}$:
	
	\begin{definition}[Additional Axiom Schemata]\label{def:extra_axioms}
		\mbox{}
		\begin{itemize}
			\item $(\mathrm{DNE})$ $\neg\neg A \to A$
			\item $(\mathrm{An})$ $(A \to \neg A) \to \neg A$
			\item $(\mathrm{DNT})$ $\neg\neg(A\to A)$
			\item $(\mathrm{DNTC})$ $\neg\neg(A\to A)\to\neg(A\to A)$
			\item $(\mathrm{An}^-)$ $(A \to \neg A) \to (\neg B \to \neg A)$
			\item $(\mathrm{ECQ})$ $(A \land \neg A) \to B$
			\item $(\mathrm{ECQ}^\top)$ $\neg(A\to A)\to B$
			\item $\FirstDisjMath$ $(\neg(A\to A)\to B)\lor(\neg\neg(C\to C)\to\neg(C\to C))$
			\item $\SecondDisjMath$ $\neg\neg(A\to A)\lor(\neg(B\to B)\to C)$
			\item $(\mathrm{Z})$ $\exists xA(x)\to\forall yA(y)$
			\item $(\mathrm{DT}_{\mathrm{An}})$ $\exists x (R(A(x)) \to \forall y R(A(y)))$ \quad (where $R(B) \coloneqq ((B \to \neg B) \to \neg B)$)
			\item $(\mathrm{LEM})$ $A \lor \neg A$
		\end{itemize}
		In $(\mathrm{Z})$, $\exists xA(x)$ and $\forall yA(y)$ are formed from a formula $A(c)$ with bound variables $x,y$ not occurring in $A(c)$ (not necessarily distinct); in $(\mathrm{DT}_{\mathrm{An}})$, $x$ and $y$ are distinct bound variables not occurring in $A(c)$.
	\end{definition}
	
	\begin{remark}\label{rem:axiom_names}
		The names of the axioms originate as follows: $(\mathrm{DNE})$ stands for Double Negation Elimination, $(\mathrm{DNT})$ for Double Negation of Truth, $(\mathrm{DNTC})$ for Double-Negated Tautology Collapse, $(\mathrm{DT}_{\mathrm{An}})$ for Drinker's Theorem restricted to Absorption of negation, and $(\mathrm{LEM})$ for the Law of Excluded Middle. The naming conventions for the other negation axioms are discussed in \cite[p.~289]{ichikura}.
	\end{remark}
	
	\begin{definition}[Extensions and intersection logics]
		\label{def:new_aux_logics}
		For axiom schemata $\mathsf{Ax}_1,\ldots,\mathsf{Ax}_n$ in
		Definition~\ref{def:extra_axioms}, the notation
		$\mathbf N+(\mathsf{Ax}_1)+\cdots+(\mathsf{Ax}_n)$ denotes the
		set of formulae provable without assumptions after adjoining their
		instances as axioms to $\mathbf N$. More generally, for a super-$\mathbf N$ predicate logic $L$, $L+(\mathsf{Ax})$ is the set of formulae provable from $\emptyset$ when the members of $L$ and the instances of $\mathsf{Ax}$ are used as axioms.
		We write $\mathbf{MQC}\coloneqq\mathbf N+(\mathrm{An})$, $\mathbf{IQC}\coloneqq\mathbf N+(\mathrm{An})+(\mathrm{ECQ})$ and $\mathbf{CQC}\coloneqq\mathbf N+(\mathrm{An})+(\mathrm{ECQ})+(\mathrm{LEM})$ for minimal, intuitionistic and classical predicate logic, and define
		\[
		\begin{aligned}
			L^{1}_{1}&\coloneqq\mathbf N+(\mathrm{DNE})+(\mathrm{Z})+\FirstDisjMath, &
			L^{1}&\coloneqq\bigl(\mathbf N+(\mathrm{DNE})+(\mathrm{ECQ}^{\top})\bigr)\cap L^{1}_{1},\\
			L^{2}_{1}&\coloneqq\mathbf N+(\mathrm{An}^{-})+(\mathrm{Z})+\SecondDisjMath, &
			L^{2}&\coloneqq\mathbf{MQC}\cap L^{2}_{1},\\
			L^{2}_{2}&\coloneqq\mathbf N+(\mathrm{An}^{-})+\SecondDisjMath+(\mathrm{DT}_{\mathrm{An}}).
		\end{aligned}
		\]
		Here $\cap$ between logics is the intersection of sets of formulae; in the names $\FirstDisjMath$ and $\SecondDisjMath$, the symbol $\cap$ is merely part of the name.
	\end{definition}
	
	\begin{remark}[Intersection method]\label{rem:suzuki_precise}
		Each logic in Definition~\ref{def:new_aux_logics} is a super-$\mathbf N$ predicate logic: $L+(\mathsf{Ax})$ is closed under (MP), (Gen) and substitution by the usual argument (cf.~\cite{ono_1987}), and it is the smallest super-$\mathbf N$ predicate logic containing $L$ and all instances of $\mathsf{Ax}$; moreover, an intersection of super-$\mathbf N$ predicate logics is again a super-$\mathbf N$ predicate logic. Suzuki~\cite[Theorem~3.1 and Remark~3.4]{suzuki_2022} constructed intermediate predicate logics with \EP but without \DP as intersections of a logic with \EP and a logic proving $(\mathrm{Z})$.
	\end{remark} 
	
	\begin{figure}[htbp]
		\centering
		\begin{tikzpicture}[
			x=1.2cm,line width=0.8pt,
			logic/.style={draw,rounded corners,fill=gray!6,align=center,inner xsep=6pt,inner ysep=3.5pt,font=\small}]
			\node[logic] (n) at (0,0) {$\mathbf N$};
			\node[logic,font=\small] (base) at (-3.2,1.2) {$\mathbf N+(\mathrm{An}^{-})$};
			\node[logic,font=\small] (td) at (-3.2,2.35) {$\mathbf N+(\mathrm{An}^{-})+(\mathrm{DT}_{\mathrm{An}})$};
			\node[logic] (kd) at (-3.2,3.5) {$L^{2}_{2}$};
			\node[logic] (l2) at (-3.2,4.65) {$L^{2}$};
			\node[logic] (mqc) at (-3.2,5.8) {$\mathbf{MQC}$};
			\node[logic] (iqc) at (-0.5,7.0) {$\mathbf{IQC}$};
			\node[logic] (cqc) at (2.2,8.2) {$\mathbf{CQC}$};
			\node[logic,font=\small] (dne) at (2.2,1.2) {$\mathbf N+(\mathrm{DNE})$};
			\node[logic,font=\small] (t1) at (0.7,2.8) {$\mathbf N+(\mathrm{DNE})+(\mathrm{DT}_{\mathrm{An}})$};
			\node[logic] (l1) at (3.7,2.8) {$L^{1}$};
			\node[logic] (l1dt) at (2.2,4.5) {$L^{1}+(\mathrm{DT}_{\mathrm{An}})$};
			\draw (n.north west)--(base.south east);
			\draw (n.north east)--(dne.south west);
			\draw (base)--(td)--(kd)--(l2)--(mqc)--(iqc)--(cqc);
			\draw (dne)--(t1)--(l1dt);
			\draw (dne)--(l1)--(l1dt);
			\draw (l1dt.north)--(cqc.south);
		\end{tikzpicture}
		\caption{Strict inclusions among super-$\mathbf N$ predicate logics.}
		\label{fig:hasse_diagram}
	\end{figure}
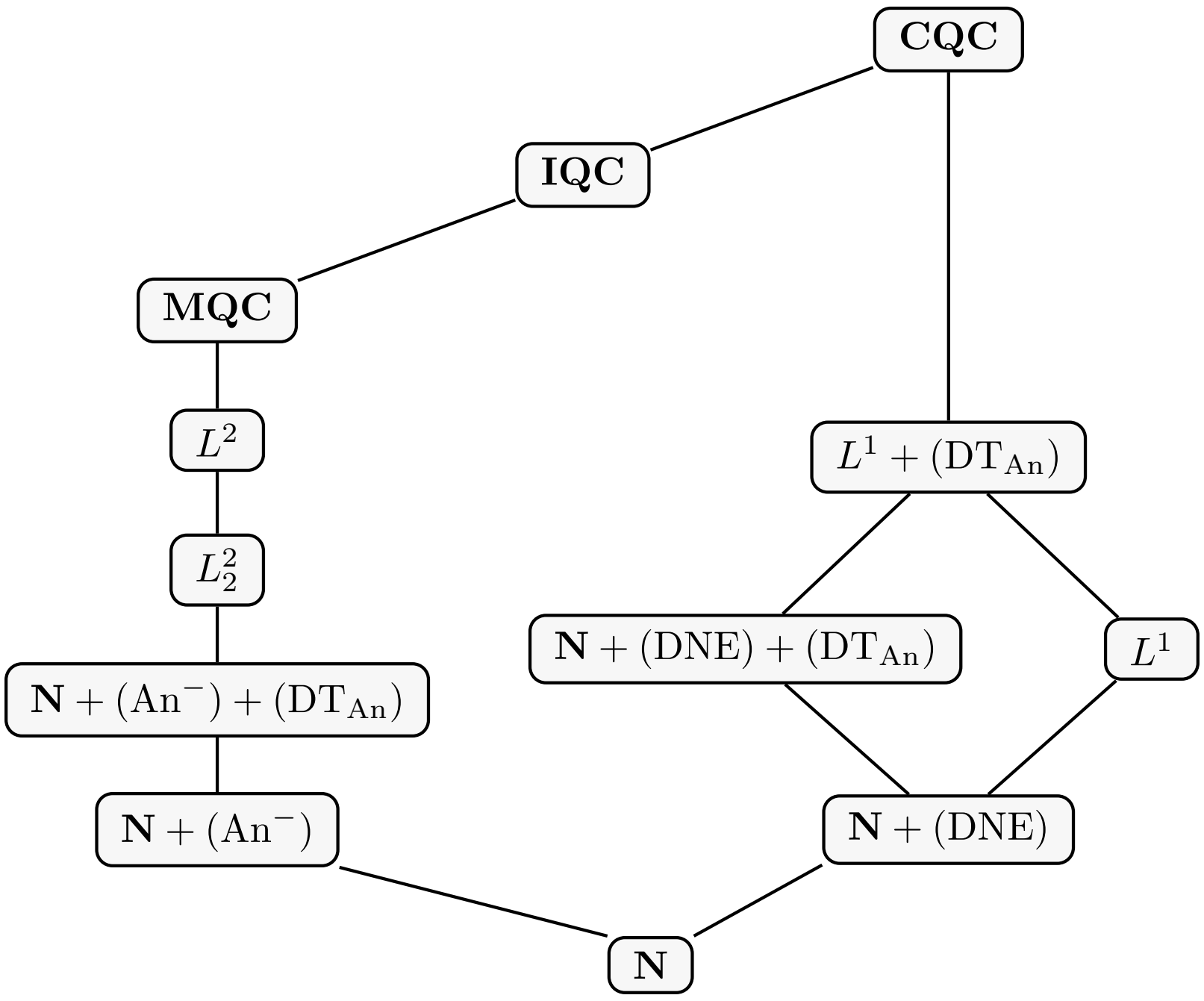
	\vspace{1em}
	
	In Figure~\ref{fig:hasse_diagram}, a line from a lower to a higher logic indicates a strict inclusion. In particular, $\mathbf{MQC}\subsetneq\mathbf{IQC}\subsetneq\mathbf{CQC}$ is well known; the other strict inclusions are proved in Propositions~\ref{prop:dne_branch} and~\ref{prop:new_strict_second_chain}.
	
	\begin{lemma}\label{lem:dnt_an_equivalence}
		The logics $\mathbf N+(\mathrm{An}^{-})+(\mathrm{DNT})$ and
		$\mathbf{MQC}$ have exactly the same theorems; in particular,
		$\mathbf N+(\mathrm{An}^{-})+(\mathrm{DNT})=\mathbf{MQC}$.
	\end{lemma}
	\begin{proof}
		Put $T\equiv C\to C$, so that $\vdash_{\mathbf N}T$.
		In $\mathbf{MQC}=\mathbf N+(\mathrm{An})$, assume $A\to\neg A$.
		By $(\mathrm{An})$ and (MP) we obtain $\neg A$, whence $\neg B\to\neg A$ by ($\mathrm{A1}$) and (MP). Discharging the assumption gives $(\mathrm{An}^{-})$.
		To prove $(\mathrm{DNT})$, assume $\neg T$. Since $T$ is a theorem, both $T$ and $\neg T$ are derivable from this assumption.
		Hence $T\leftrightarrow\neg T$ is derivable. By ($\mathrm{N}$) and (MP) we obtain $\neg T\leftrightarrow\neg\neg T$, and using $\neg T$ we infer $\neg\neg T$.
		Discharging the assumption yields $\neg T\to\neg\neg T$.
		The instance of $(\mathrm{An})$ with $A\equiv\neg T$ now gives $\neg\neg T$ by (MP).
		
		Conversely, in $\mathbf N+(\mathrm{An}^{-})+(\mathrm{DNT})$, assume $A\to\neg A$.
		By $(\mathrm{An}^{-})$ with $B\equiv\neg T$ we obtain $\neg\neg T\to\neg A$.
		By $(\mathrm{DNT})$ and (MP) it follows that $\neg A$. Discharging the assumption gives $(\mathrm{An})$.
	\end{proof}
	
	\begin{lemma}
		\label{lem:ecqtop_equivalence}
		Over $\mathbf N$, the schema $(A\land\neg A)\to B$ is equivalent to
		$(\mathrm{ECQ}^{\top}):\neg(C\to C)\to B$.
	\end{lemma}
	\begin{proof}
		Again put $T\equiv C\to C$.
		In the extension by $(\mathrm{ECQ})$, assume $\neg T$. Since $T$ is a theorem, we obtain $T\land\neg T$.
		The instance $(T\land\neg T)\to B$ of $(\mathrm{ECQ})$ yields $B$ by (MP).
		Discharging $\neg T$ gives $\neg T\to B$.
		
		Conversely, work in the extension by $(\mathrm{ECQ}^{\top})$ and assume $A\land\neg A$.
		Both $A$ and $\neg A$ follow. Since $T$ is a theorem, we can derive $A\leftrightarrow T$ from the assumption.
		By ($\mathrm{N}$) and (MP) we obtain $\neg A\leftrightarrow\neg T$, whence $\neg T$ follows from $\neg A$.
		The instance $\neg T\to B$ of $(\mathrm{ECQ}^{\top})$ gives $B$.
		Discharging the assumption yields $(A\land\neg A)\to B$.
	\end{proof}
	
	\section{Topological Models}\label{sec:models}
	
	We introduce a topological semantics (cf.~\cite{rasiowa_sikorski}) and prove soundness. In Section~\ref{sec:model_theoretic_failures}, we use topological models to give counterexamples to \DP and to \EP for specific logics.
	
	\begin{definition}[Topological Semantics]\label{def:general_topology}
		A topological model is defined as a tuple $\mathcal{M} = \langle X, \tau, N, D, v \rangle$ satisfying the following conditions:
		\begin{enumerate}
			\item $\langle X, \tau \rangle$ is a non-empty topological space.
			
			\item The \emph{negation function} is a map $N\colon\tau\to\tau$ satisfying the locality condition
			\[ N(V)\cap U = N(V\cap U)\cap U \quad \text{for any open sets } U, V \in \tau. \]
			
			\item $D$ is a non-empty set called the individual domain.
			
			\item $v$ is a valuation function that assigns each $n$-ary predicate symbol $P_i^n$ and each tuple $\vec d\in D^n$ to an open set $v(P_i^n,\vec d)\in\tau$.
		\end{enumerate}
		An assignment is a map $s\colon\mathit{Var}\to D$. For $a\in\mathit{Var}$ and $d\in D$, the assignment $s[a\mapsto d]$ maps $a$ to $d$ and agrees with $s$ on every other free variable.
		
		The evaluation map $F\mapsto\jump F^{\mathcal M}_s$ takes formulae to open subsets of $X$. When the model is clear from the context, we omit the superscript $\mathcal M$ in subsequent calculations. Its defining clauses are:
		\begin{itemize}
			\item $\jump{P_i^n(a_1, \dots, a_n)}^{\mathcal M}_s = v(P_i^n, s(a_1), \dots, s(a_n))$,
			
			\item $\jump{A \land B}^{\mathcal M}_s = \jump{A}^{\mathcal M}_s \cap \jump{B}^{\mathcal M}_s$,
			
			\item $\jump{A \lor B}^{\mathcal M}_s = \jump{A}^{\mathcal M}_s \cup \jump{B}^{\mathcal M}_s$,
			
			\item $\jump{A \to B}^{\mathcal M}_s = \operatorname{Int}((X \setminus \jump{A}^{\mathcal M}_s) \cup \jump{B}^{\mathcal M}_s)$,
			
			\item $\jump{\neg A}^{\mathcal M}_s = N(\jump{A}^{\mathcal M}_s)$,
			
			\item $\jump{\forall x A(x)}^{\mathcal M}_s = \operatorname{Int}\left(\bigcap_{d \in D} \jump{A(a)}^{\mathcal M}_{s[a \mapsto d]}\right)$,
			
			\item $\jump{\exists x A(x)}^{\mathcal M}_s = \bigcup_{d \in D} \jump{A(a)}^{\mathcal M}_{s[a \mapsto d]}$,
		\end{itemize}
		where the free variable $a$, which represents
		the variable bound by $x$, is chosen fresh: in particular,
		$a\notin \operatorname{FV}(\forall x A(x))$ or
		$a\notin \operatorname{FV}(\exists x A(x))$, respectively.
		
		For a model $\mathcal M$, let $\mathcal M,s\Vdash A$ mean
		$\jump A^{\mathcal M}_s=X_{\mathcal M}$. For a class $\mathcal K$
		of topological models and an arbitrary set of formulae $\Gamma$,
		define \emph{local (pointwise) semantic consequence} by
		\begin{equation}\label{eq:local_consequence}
			\Gamma\Vdash_{\mathcal K}A
			\quad\Longleftrightarrow\quad
			\forall\mathcal M\in\mathcal K\ \forall s\;
			\left(
			\bigcap_{B\in\Gamma}\jump B^{\mathcal M}_s
			\subseteq\jump A^{\mathcal M}_s
			\right).
		\end{equation}
		We write $\mathcal K_{\mathbf N}$ for the class of all
		topological models of $\mathbf N$.
	\end{definition}
	
	The locality condition makes $(\mathrm N)$ valid; see the proof of Theorem~\ref{thm:soundness}. 
	
	\begin{lemma}\label{lem:eval_facts}
		Let $\mathcal M$ be a topological model, $s$ an assignment and $A,B$ formulae.
		\begin{enumerate}[label=\textup{(\roman*)}]
			\item If $s$ and $s'$ agree on $\operatorname{FV}(A)$, then $\jump A_s=\jump A_{s'}$.
			\item If $a\notin \operatorname{FV}(\forall xA(x))$, then $\jump{A(b)}_s=\jump{A(a)}_{s[a\mapsto s(b)]}$ for every free variable $b$; in particular, the quantifier clauses do not depend on the choice of $a$.
			\item For every open set $I$, $I\subseteq\jump{A\to B}_s$ if and only if $I\cap\jump A_s\subseteq\jump B_s$. In particular, $\jump{A\to B}_s=X$ if and only if $\jump A_s\subseteq\jump B_s$.
		\end{enumerate}
	\end{lemma}
	\begin{proof}
		Items (i) and (ii) are proved by induction on $A$. For (iii), note that $I\subseteq\operatorname{Int}(Y)$ if and only if $I\subseteq Y$, because $I$ is open.
	\end{proof}
	
	Each of the following conditions suffices for the validity of the corresponding schema.
	
	\begin{definition}[Topological conditions for additional axioms]
		\label{def:topological_conditions}
		Let $\mathcal M=\langle X,\tau,N,D,v\rangle$ be a topological model, and put $R^I(U)\coloneqq\operatorname{Int}\bigl((X\setminus\operatorname{Int}((X\setminus U)\cup N(U)))\cup N(U)\bigr)$ for $U\in\tau$. Let $U$, $V$ and $W$ be open sets in $\tau$, and let $(U_d)_{d\in D}$ be a family of open sets in $\tau$. We consider the following conditions:
		\begin{itemize}
			\item $(\mathrm{DNE})^I$: $N(N(U))\subseteq U$.
			\item $(\mathrm{DNT})^I$: $N(N(X))=X$.
			\item $(\mathrm{DNTC})^I$: $N(N(X))\subseteq N(X)$.
			\item $(\mathrm{An})^I$:
			$\operatorname{Int}((X\setminus U)\cup N(U))\subseteq N(U)$.
			\item $(\mathrm{An}^{-})^I$: $\operatorname{Int}((X\setminus U)\cup N(U))
			\subseteq\operatorname{Int}((X\setminus N(V))\cup N(U))$.
			\item $(\mathrm{ECQ})^I$: $U\cap N(U)=\emptyset$.
			\item $(\mathrm{ECQ}^{\top})^I$: $N(X)=\emptyset$.
			\item $\FirstDisjMath^I$: $\operatorname{Int}((X\setminus N(X))\cup W)
			\cup\operatorname{Int}((X\setminus N(N(X)))\cup N(X))=X$.
			\item $\SecondDisjMath^I$:
			$N(N(X))\cup\operatorname{Int}((X\setminus N(X))\cup W)=X$.
			\item $(\mathrm{LEM})^I$: $U\cup N(U)=X$.
			\item $(\mathrm{Z})^I$: $\bigcup_{d\in D}U_d\subseteq
			\operatorname{Int}(\bigcap_{d\in D}U_d)$.
			\item $(\mathrm{DT}_{\mathrm{An}})^I$: $\bigcup_{d\in D}\operatorname{Int}\left(
			(X\setminus R^I(U_d))\cup
			\operatorname{Int}\Bigl(\bigcap_{e\in D}R^I(U_e)\Bigr)
			\right)=X$.
		\end{itemize}
		We say that $\mathcal M$ \emph{satisfies the condition} $(\mathsf{Ax})^I$ if the corresponding condition holds for all choices of the open sets or $D$-indexed families of open sets in its statement. We say that $\mathcal M$ \emph{validates the schema} $(\mathsf{Ax})$ if each instance has the value $X$ under every assignment.
	\end{definition}
	
	\begin{definition}[Topological models of a super-$\mathbf N$ predicate logic]
		\label{def:semantic_consequence_logic}
		Let $L$ be a super-$\mathbf N$ predicate logic. Define
		\[
		\mathcal K_L
		\coloneqq\left\{\mathcal M:\,
		\mathcal M\text{ is a topological model and }
		\jump F^{\mathcal M}_s=X_{\mathcal M}
		\text{ for every }F\in L\text{ and every }s\right\}.
		\]
		The members of $\mathcal K_L$ are called \emph{models} of $L$.
		We write $\Gamma\Vdash_L A$ for
		$\Gamma\Vdash_{\mathcal K_L}A$, and
		$\Vdash_L A$ for $\emptyset\Vdash_L A$.
	\end{definition}
	
	\begin{theorem}[Soundness Theorem]\label{thm:soundness}
		Let $L$ be a super-$\mathbf N$ predicate logic.
		For every set $\Gamma$ of formulae and every formula $A$, if $\Gamma\vdash_L A$, then $\Gamma\Vdash_L A$.
	\end{theorem}
	\begin{proof}
		Fix a derivation $(B_1,\Delta_1),\ldots,(B_m,\Delta_m)=(A,\Delta_m)$
		of $A$ from $\Gamma$, and let
		$\mathcal M=\langle X,\tau,N,D,v\rangle\in\mathcal K_L$.
		Each $\Delta_i\subseteq\Gamma$ is finite. For each assignment
		$s$, put $I_{i,s}\coloneqq\bigcap_{C\in\Delta_i}\jump C_s^{\mathcal M}$; if $\Delta_i=\emptyset$, then $I_{i,s}=X$ by the usual convention for intersections of subsets of $X$.
		Each formula is interpreted as an open subset of $X$. Since $\Delta_i$ is finite, $I_{i,s}$ is open. We prove by induction on the derivation that, for every line $i$ and every assignment $s$,
		\begin{equation}\label{eq:soundness_invariant}
			I_{i,s}\subseteq\jump{B_i}_s^{\mathcal M}.
		\end{equation}
		
		\noindent\textbf{Base cases (premises and axioms).}
		If $B_i\in\Gamma$ is introduced as a premise, then
		$\Delta_i=\{B_i\}$, and hence $I_{i,s}=\jump{B_i}_s^{\mathcal M}$.
		If $B_i$ is introduced as an axiom, then $B_i\in L$ and $\Delta_i=\emptyset$. By Definition~\ref{def:semantic_consequence_logic}, $\jump{B_i}^{\mathcal M}_s=X=I_{i,s}$. For use in Section~\ref{sec:model_theoretic_failures}, we also verify the validity of the generating axioms under the conditions stated below. Let $C_1$, $C_2$, and $C_3$ be arbitrary formulae, and put $U=\jump{C_1}_s$, $V=\jump{C_2}_s$, and $W=\jump{C_3}_s$.
		
		\begin{itemize}
			\item $(\mathrm{A1})$ $C_1 \to (C_2 \to C_1)$: Since $\jump{C_2\to C_1}_s=\operatorname{Int}((X\setminus V)\cup U)$ and $U$ is open,
			$U\subseteq (X\setminus V)\cup U$ implies $U\subseteq\jump{C_2\to C_1}_s$.
			Thus, $(X \setminus U) \cup \jump{C_2 \to C_1}_s = (X \setminus U) \cup \operatorname{Int}((X \setminus V) \cup U) = X$.
			Taking the interior yields $X$.
			
			The validity of ($\mathrm{A2}$)--($\mathrm{A8}$) and ($\mathrm{Q1}$)--($\mathrm{Q4}$) is straightforward to verify.
		\end{itemize}
		
		\begin{itemize}			
			\item $(\mathrm{N})$ $(C_1 \leftrightarrow C_2) \to (\neg C_1 \leftrightarrow \neg C_2)$: The evaluation of $\jump{C_1 \leftrightarrow C_2}_s$ yields an open set $I_1 = \operatorname{Int}((X \setminus U) \cup V) \cap \operatorname{Int}((X \setminus V) \cup U)$. Since $\operatorname{Int}(S)\subseteq S$ for every $S\subseteq X$, we have $I_1 \subseteq (X \setminus U) \cup V$ and $I_1 \subseteq (X \setminus V) \cup U$. 
			
			Each inclusion yields $I_1\cap U\subseteq V$ and $I_1\cap V\subseteq U$, respectively. Therefore, $I_1\cap U = I_1\cap V$ holds.
			
			By the locality condition for $N$ assumed for the model, we have $N(U \cap I_1) \cap I_1 = I_1 \cap N(U)$ and $N(V \cap I_1) \cap I_1 = I_1 \cap N(V)$. Since $I_1 \cap U = I_1 \cap V$, we obtain $I_1 \cap N(U) = I_1 \cap N(V)$.
			
			This equality implies that $I_1 \subseteq (X \setminus N(U)) \cup N(V)$ and $I_1 \subseteq (X \setminus N(V)) \cup N(U)$. Because $I_1$ is an open set, it follows that:
			\[ I_1 \subseteq \operatorname{Int}((X \setminus N(U)) \cup N(V)) \quad \text{and} \quad I_1 \subseteq \operatorname{Int}((X \setminus N(V)) \cup N(U)). \]
			
			The intersection of these two interiors is the evaluation of $\jump{\neg C_1 \leftrightarrow \neg C_2}_s$. Thus, $I_1 \subseteq \jump{\neg C_1 \leftrightarrow \neg C_2}_s$. Consequently, $(X \setminus \jump{C_1\leftrightarrow C_2}_s) \cup \jump{\neg C_1 \leftrightarrow \neg C_2}_s = X$, and taking the interior yields $X$.
		\end{itemize}
		
		In each of the following computations, assume that the model satisfies the condition in Definition~\ref{def:topological_conditions} corresponding to the displayed schema.
		\begin{itemize}
			\item $(\mathrm{DNE})$ $\neg\neg C_1\to C_1$: Its value is
			$\operatorname{Int}((X\setminus N(N(U)))\cup U)$.
			Since $(\mathrm{DNE})^I$ says $N(N(U))\subseteq U$,
			the union is $X$, and its interior is $X$.
			
			\item $(\mathrm{DNT})$ $\neg\neg(C_1\to C_1)$: The value of
			$C_1\to C_1$ is $X$, so the value of the entire axiom is
			$N(N(X))=X$ by $(\mathrm{DNT})^I$.
			
			\item $(\mathrm{DNTC})$
			$\neg\neg(C_1\to C_1)\to\neg(C_1\to C_1)$:
			The antecedent has the value $N(N(X))$, and the consequent has the value $N(X)$. By $(\mathrm{DNTC})^I$, we have $N(N(X))\subseteq N(X)$. Lemma~\ref{lem:eval_facts}(iii) therefore gives $\jump{\neg\neg(C_1\to C_1)\to\neg(C_1\to C_1)}_s=X$.
			
			\item $(\mathrm{An})$:
			The antecedent $C_1\to\neg C_1$ has the value $\operatorname{Int}((X\setminus U)\cup N(U))$. By $(\mathrm{An})^I$, this set is contained in $N(U)=\jump{\neg C_1}_s$.
			
			\item $(\mathrm{ECQ})$:
			Under $(\mathrm{ECQ})^I$, the antecedent $C_1\land\neg C_1$ has the value $U\cap N(U)=\emptyset$. Hence $(C_1\land\neg C_1)\to C_2$ has the value $X$.
			
			\item $(\mathrm{ECQ}^{\top})$:
			By $(\mathrm{ECQ}^{\top})^I$, we have $N(X)=\emptyset$. Thus $\neg(C_1\to C_1)\to C_2$ has the value $X$.
			
			\item $(\mathrm{LEM})$ $C_1\lor\neg C_1$:
			Its value is $U\cup N(U)=X$ by $(\mathrm{LEM})^I$.
			
			\item $(\mathrm{An}^{-})$:
			The antecedent and consequent evaluate to
			$\operatorname{Int}((X\setminus U)\cup N(U))$ and
			$\operatorname{Int}((X\setminus N(V))\cup N(U))$,
			respectively. Their inclusion is precisely
			$(\mathrm{An}^{-})^I$.
			
			\item $\FirstDisjMath$: By the identity $\jump{C_1\to C_1}_s=X$,
			the two disjuncts evaluate respectively to
			$\operatorname{Int}((X\setminus N(X))\cup W)$ and
			$\operatorname{Int}((X\setminus N(N(X)))\cup N(X))$.
			Their union is $X$ by $\FirstDisjMath^I$.
			\item $\SecondDisjMath$: Its left disjunct has the value $N(N(X))$,
			and its right disjunct has the value
			$\operatorname{Int}((X\setminus N(X))\cup W)$.
			Their union is $X$ by $\SecondDisjMath^I$.
			\item $(\mathrm{Z})$: For each $d$ put $U_d=\jump{F(a)}_{s[a\mapsto d]}$.
			Its antecedent has the value $\bigcup_dU_d$ and its consequent
			has the value $\operatorname{Int}(\bigcap_dU_d)$.
			Hence $(\mathrm{Z})^I$ makes the implication valid.
			
			\item $(\mathrm{DT}_{\mathrm{An}})$:
			For each $d\in D$ put $U_d=\jump{A(a)}_{s[a\mapsto d]}$.
			The value of $R(A(a))$ is $R^I(U_d)$; hence the
			universal consequent has the value
			$\operatorname{Int}(\bigcap_{e\in D}R^I(U_e))$.
			Applying the implication and existential clauses yields exactly
			the expression in $(\mathrm{DT}_{\mathrm{An}})^I$.
			
		\end{itemize}
		Thus each condition in Definition~\ref{def:topological_conditions} guarantees the validity of the corresponding schema. Moreover, since the axioms of $\mathbf N$ are valid in every topological model and (MP) and (Gen) preserve validity, any topological model validating the schemata $\mathsf{Ax}_1,\ldots,\mathsf{Ax}_n$ is a model of $\mathbf N+(\mathsf{Ax}_1)+\cdots+(\mathsf{Ax}_n)$.
		
		\noindent\textbf{Induction cases.}\par\smallskip\noindent\textbf{(MP).}
		Suppose $B_j=E$, $B_l=(E\to B_i)$, and
		$\Delta_i=\Delta_j\cup\Delta_l$. Then $I_{i,s}=I_{j,s}\cap I_{l,s}$.
		Put $U=\jump E_s^{\mathcal M}$ and $V=\jump{B_i}_s^{\mathcal M}$. Applying the induction hypothesis to lines $j$ and $l$, we obtain
		\[
		I_{i,s}\subseteq U\cap\operatorname{Int}((X\setminus U)\cup V)
		\subseteq U\cap((X\setminus U)\cup V)\subseteq V.
		\]
		
		\noindent\textbf{(Gen).}
		Suppose $(B_i,\Delta_i)=(\forall xC(x),\Delta)$ is
		obtained from $(B_j,\Delta_j)=(C(a),\Delta)$, where
		$a\notin \operatorname{FV}(\Delta)$. Let $s$ be any assignment. For each
		$d\in D$, put $s_d\coloneqq s[a\mapsto d]$. Since $a\notin \operatorname{FV}(\Delta)$, Lemma~\ref{lem:eval_facts}(i) yields $\jump E_{s_d}^{\mathcal M}=\jump E_s^{\mathcal M}$ for every $E\in\Delta$.
		Consequently,
		\[
		I_{j,s_d}=\bigcap_{E\in\Delta}\jump E_{s_d}^{\mathcal M}
		=\bigcap_{E\in\Delta}\jump E_s^{\mathcal M}=I_{i,s}.
		\]
		The induction hypothesis for line $j$ at $s_d$ yields $I_{j,s_d}\subseteq\jump{C(a)}_{s_d}^{\mathcal M}$.
		Hence $I_{i,s}\subseteq\jump{C(a)}_{s_d}^{\mathcal M}$ for every $d\in D$, and thus $I_{i,s}\subseteq\bigcap_{d\in D}\jump{C(a)}_{s_d}^{\mathcal M}$.
		Since $I_{i,s}$ is open, the definition of $\operatorname{Int}$ yields
		\[
		I_{i,s}\subseteq\operatorname{Int}\left(\bigcap_{d\in D}\jump{C(a)}_{s_d}^{\mathcal M}\right)
		=\jump{\forall xC(x)}_s^{\mathcal M}=\jump{B_i}_s^{\mathcal M}.
		\]
		
		The induction proves \eqref{eq:soundness_invariant} for all
		four kinds of derivation lines. At the final line,
		$B_m=A$ and $\Delta_m\subseteq\Gamma$. Therefore,
		\[
		\bigcap_{E\in\Gamma}\jump E_s^{\mathcal M}
		\subseteq\bigcap_{E\in\Delta_m}\jump E_s^{\mathcal M}
		=I_{m,s}\subseteq\jump A_s^{\mathcal M}.
		\]
		As $\mathcal M$ and $s$ were arbitrary, this is exactly
		$\Gamma\Vdash_{\mathcal K_L}A$.
		
	\end{proof}

	\section{Failures of the Disjunction and Existence Properties}\label{sec:model_theoretic_failures}
	
	We use topological models to give counterexamples to \DP and to \EP for several logics. All unprovability claims follow from Theorem~\ref{thm:soundness}. The schema $(\mathrm{Z})$ is used only in the auxiliary logics $L^1_1$ and $L^2_1$.
	
	\begin{definition}[Disjunction and existence properties]\label{def:dp}
		Let $L$ be a super-$\mathbf N$ predicate logic.
		
		\begin{itemize}
			\item[(\DP)] $L$ has the \emph{disjunction property} if, for all formulae $A$ and $B$, $\vdash_L A\lor B$ implies $\vdash_L A$ or $\vdash_L B$.
			\item[(\EP)] $L$ has the \emph{existence property} if, for every formula $\exists xA(x)$, $\vdash_L\exists xA(x)$ implies $\vdash_L A(a)$ for some free variable $a$.
		\end{itemize}

	\end{definition}
	
	On a topological space $(X,\tau)$, define
	$N_{\bot},N_{\top},N_{\mathrm{id}}\colon\tau\to\tau$ by
	$N_{\bot}(V)\coloneqq\emptyset$, $N_{\top}(V)\coloneqq X$,
	and $N_{\mathrm{id}}(V)\coloneqq V$ for every $V\in\tau$.
	If $X\setminus V\in\tau$ for every $V\in\tau$, also define
	$N_{\mathrm{cl}}\colon\tau\to\tau$ by $N_{\mathrm{cl}}(V)\coloneqq X\setminus V$.
	
	\begin{lemma}\label{lem:one_point_negations}
		Let $X=\{w\}$, $\tau=\{\emptyset,X\}$, and $D=\{d\}$.
		Each of $N_{\bot},N_{\top},N_{\mathrm{id}}$, and $N_{\mathrm{cl}}$ satisfies locality.
		For every valuation $v$, the resulting model validates $(\mathrm{Z})$ and
		$(\mathrm{DT}_{\mathrm{An}})$. It also validates the following schemata
		according to its negation function:
		\begin{enumerate}[label=\textup{(\roman*)},leftmargin=*]
			\item For $N_{\bot}$: $(\mathrm{DNE})$, $(\mathrm{An}^{-})$, $(\mathrm{ECQ})$,
			$(\mathrm{ECQ}^{\top})$, and $\SecondDisjMath$.
			\item For $N_{\top}$: $(\mathrm{An}^{-})$ and $(\mathrm{DNT})$.
			\item For $N_{\mathrm{id}}$: $(\mathrm{DNE})$ and $\FirstDisjMath$.
			\item For $N_{\mathrm{cl}}$: $(\mathrm{DNE})$ and $(\mathrm{ECQ}^{\top})$.
		\end{enumerate}
	\end{lemma}
	\begin{proof}
		Since $\tau=\{\emptyset,X\}$ is discrete, we have $\operatorname{Int}(U)=U$ and $\operatorname{Int}((X\setminus U)\cup V)=(X\setminus U)\cup V$ for all $U,V\subseteq X$.
		For each negation function we first verify locality and the conditions
		of Definition~\ref{def:topological_conditions} for the schemata listed in its case.
		Throughout the proof, $U,V,W$ denote arbitrary members of $\tau$.
		\begin{enumerate}[label=\textup{(\roman*)},leftmargin=*,itemsep=0.45em]
			\item For $N_{\bot}$, locality follows from $N_{\bot}(V)\cap U=\emptyset=N_{\bot}(V\cap U)\cap U$.
			We also have $N_{\bot}(N_{\bot}(U))=\emptyset\subseteq U$, which gives $(\mathrm{DNE})^I$.
			The identities $U\cap N_{\bot}(U)=\emptyset$ and $N_{\bot}(X)=\emptyset$
			give $(\mathrm{ECQ})^I$ and $(\mathrm{ECQ}^{\top})^I$, respectively.
			The right-hand side of $(\mathrm{An}^{-})^I$ is $\operatorname{Int}((X\setminus N_{\bot}(V))\cup N_{\bot}(U))=\operatorname{Int}(X\cup\emptyset)=X$,
			so the required inclusion holds. Since
			$N_{\bot}(X)=\emptyset$, we have $N_{\bot}(N_{\bot}(X))\cup\operatorname{Int}((X\setminus N_{\bot}(X))\cup W)=\emptyset\cup X=X$,
			which verifies $\SecondDisjMath^I$.
			
			\item For $N_{\top}$, locality follows from $N_{\top}(V)\cap U=U=N_{\top}(V\cap U)\cap U$.
			The right-hand side of $(\mathrm{An}^{-})^I$ is again $X$, since $\operatorname{Int}((X\setminus N_{\top}(V))\cup N_{\top}(U))=\operatorname{Int}(\emptyset\cup X)=X$.
			Hence $(\mathrm{An}^{-})^I$ holds. The identity
			$N_{\top}(N_{\top}(X))=X$ gives $(\mathrm{DNT})^I$.
			
			\item For $N_{\mathrm{id}}$, we have $N_{\mathrm{id}}(V)\cap U=V\cap U=N_{\mathrm{id}}(V\cap U)\cap U$ and $N_{\mathrm{id}}(N_{\mathrm{id}}(U))=U$.
			These equalities give locality and $(\mathrm{DNE})^I$, respectively.
			Since $N_{\mathrm{id}}(X)=N_{\mathrm{id}}(N_{\mathrm{id}}(X))=X$,
			the union on the left-hand side of $\FirstDisjMath^I$ equals
			$\operatorname{Int}(W)\cup\operatorname{Int}(X)=W\cup X=X$.
			This verifies $\FirstDisjMath^I$.
			
			\item For $N_{\mathrm{cl}}$, locality follows from $N_{\mathrm{cl}}(V)\cap U=U\setminus V=N_{\mathrm{cl}}(V\cap U)\cap U$.
			The identities $N_{\mathrm{cl}}(N_{\mathrm{cl}}(U))=U$
			and $N_{\mathrm{cl}}(X)=\emptyset$ give $(\mathrm{DNE})^I$
			and $(\mathrm{ECQ}^{\top})^I$, respectively.
		\end{enumerate}
		Finally, let $(U_e)_{e\in D}$ be any family of open subsets of $X$.
		Since $D=\{d\}$ and $U_d$ is open, we have $\bigcup_{e\in D}U_e=U_d=\operatorname{Int}\bigl(\bigcap_{e\in D}U_e\bigr)$.
		This gives $(\mathrm{Z})^I$. Put $V\coloneqq R^I(U_d)$, which is open since $R^I$ maps open sets to open sets.
		Then $\operatorname{Int}(\bigcap_{e\in D}R^I(U_e))=V$.
		The union in $(\mathrm{DT}_{\mathrm{An}})^I$ has a single term,
		$\operatorname{Int}((X\setminus V)\cup V)=X$, so this condition also holds.
		The conditions just proved apply, in particular, to the values of formulae
		under every valuation and assignment. Hence each model validates $(\mathrm{Z})$,
		$(\mathrm{DT}_{\mathrm{An}})$, and the schemata listed in its case.
	\end{proof}
	
	Lemma~\ref{lem:one_point_negations} holds for every valuation $v$.
	For the four models below, take $X$, $\tau$, and $D$ as in that lemma
	and fix the valuation $v_0$ given by $v_0(Q,\vec d)=\emptyset$
	for every $n$-ary predicate letter $Q$ and every $\vec d\in D^n$.
	\begin{center}
		\begin{tabular}{@{}ll@{\qquad}ll@{}}
			\OneBotMarkDef & $\langle X,\tau,N_{\bot},D,v_0\rangle$ &
			\OneTopMarkDef & $\langle X,\tau,N_{\top},D,v_0\rangle$\\
			\OneIdMarkDef  & $\langle X,\tau,N_{\mathrm{id}},D,v_0\rangle$ &
			\OneClMarkDef  & $\langle X,\tau,N_{\mathrm{cl}},D,v_0\rangle$
		\end{tabular}
	\end{center}
	
	For the rest of this section, fix a nullary predicate letter $q$ and a
	unary predicate letter $P$. We use the following abbreviations throughout:
	\[
	\begin{aligned}
		\mathcal{T}&\coloneqq(q\to q),
		&\mathcal{H}_1&\coloneqq\neg\mathcal{T}\to q,
		&\mathcal{J}_1&\coloneqq\neg\neg\mathcal{T}\to\neg\mathcal{T},\\
		\mathcal{H}_2&\coloneqq\neg\neg\mathcal{T},
		\\
		\mathcal{C}_P&\coloneqq\exists x\bigl(R(P(x))\to\forall yR(P(y))\bigr),
		&\mathcal{W}_b&\coloneqq R(P(b))\to\forall yR(P(y)).
	\end{aligned}
	\]
	Here $b$ is any free variable, and $R$ is defined in
	Definition~\ref{def:extra_axioms}. In particular, $v_0(q)=\emptyset$.
	
	\begin{theorem}
		\label{thm:new_intersection_dp_failure}
		Neither $L^1$ nor $L^2$ has \DP.
	\end{theorem}
	\begin{proof}
		
		Each of $L^1$ and $L^2$ proves a disjunction without proving either disjunct.
		\begin{enumerate}[label=\textup{(\roman*)},leftmargin=*,itemsep=0.65em]
			\item \emph{$L^1$.}
			\begin{enumerate}[label=\textup{(\alph*)},leftmargin=*,itemsep=0.25em]
				\item \emph{Derivability of $\mathcal{H}_1\lor\mathcal{J}_1$.}
				Since $\mathcal{H}_1$ is an $(\mathrm{ECQ}^{\top})$ instance
				and $\mathcal{H}_1\lor \mathcal{J}_1$ is a $\FirstDisjMath$ instance,
				$\mathcal{H}_1\lor \mathcal{J}_1$ is provable in both $\mathbf N+(\mathrm{DNE})+(\mathrm{ECQ}^{\top})$ and $L^1_1$.
				Since $L^1$ is the intersection of these two logics,
				$\vdash_{L^1}\mathcal{H}_1\lor \mathcal{J}_1$.
				\item \emph{Refutation of $\mathcal{H}_1$.}
				By Lemma~\ref{lem:one_point_negations}, \OneIdMark is a model of $L^1_1$. In this model, $\jump{\mathcal{H}_1}=\operatorname{Int}((X\setminus X)\cup\emptyset)=\emptyset$.
				Hence $\nvdash_{L^1_1}\mathcal{H}_1$, and therefore
				$\nvdash_{L^1}\mathcal{H}_1$.
				\item \emph{Refutation of $\mathcal{J}_1$.}
				By Lemma~\ref{lem:one_point_negations}, \OneClMark is a model of
				$\mathbf N+(\mathrm{DNE})+(\mathrm{ECQ}^{\top})$. In this model, $\jump{\mathcal{J}_1}=\operatorname{Int}((X\setminus X)\cup\emptyset)=\emptyset$.
				Thus $\nvdash_{L^1}\mathcal{J}_1$.
			\end{enumerate}
			\item \emph{$L^2$.}
			\begin{enumerate}[label=\textup{(\alph*)},leftmargin=*,itemsep=0.25em]
				\item \emph{Derivability of $\mathcal{H}_2\lor\mathcal{H}_1$.}
				By Lemma~\ref{lem:dnt_an_equivalence} and the $\SecondDisjMath$ schema, $\mathcal{H}_2\lor \mathcal{H}_1$ is provable in both $\mathbf{MQC}$ and $L^2_1$.
				Consequently $\vdash_{L^2}\mathcal{H}_2\lor \mathcal{H}_1$.
				\item \emph{Refutation of $\mathcal{H}_2$.}
				By Lemma~\ref{lem:one_point_negations}, \OneBotMark is a model of $L^2_1$. In this model, $\jump{\mathcal{H}_2}=N_{\bot}(N_{\bot}(X))=\emptyset$.
				Hence $\nvdash_{L^2}\mathcal{H}_2$.
				\item \emph{Refutation of $\mathcal{H}_1$.}
				By Lemmas~\ref{lem:one_point_negations} and~\ref{lem:dnt_an_equivalence}, \OneTopMark is a model of $\mathbf{MQC}$. In this model, $\jump{\mathcal{H}_1}=\operatorname{Int}((X\setminus X)\cup\emptyset)=\emptyset$.
				Therefore $\nvdash_{L^2}\mathcal{H}_1$.
			\end{enumerate}
		\end{enumerate}
		Thus \DP\ fails in both $L^1$ and $L^2$.
		
	\end{proof}
	
	For parts \hyperlink{step:dt-ii}{(ii)}--\hyperlink{step:dt-iv}{(iv)}
	of the following proof, we use the two-individual model
	\begin{center}
		\TwoBotMarkDef\qquad $\mathcal M=\langle X,\tau,N_{\bot},D',v\rangle$,
	\end{center}
	where $X$ and $\tau$ are as in Lemma~\ref{lem:one_point_negations}
	and $D'=\{\alpha,\beta\}$ with $\alpha\ne\beta$. Set $v(P,\alpha)=X$,
	$v(P,\beta)=\emptyset$, and assign $\emptyset$ to every other
	predicate instance.
	
	\begin{theorem}\label{thm:new_dt_both_failure}
		Neither $L^1+(\mathrm{DT}_{\mathrm{An}})$ nor $L^2_2$ has \DP or \EP. Moreover, neither $\mathbf N+(\mathrm{DNE})+(\mathrm{DT}_{\mathrm{An}})$ nor $\mathbf N+(\mathrm{An}^{-})+(\mathrm{DT}_{\mathrm{An}})$ has \EP.
	\end{theorem}
	\begin{proof}
		
		\begin{enumerate}[label=\textup{(\roman*)},leftmargin=*,itemsep=0.75em]
			\item \emph{Failure of \DP\ in $L^1+(\mathrm{DT}_{\mathrm{An}})$.}
			The disjunction $\mathcal{H}_1\lor \mathcal{J}_1$ belongs to $L^1$, and hence $\vdash_{L^1+(\mathrm{DT}_{\mathrm{An}})}\mathcal{H}_1\lor \mathcal{J}_1$.
			Models \OneIdMark and \OneClMark validate $(\mathrm{DT}_{\mathrm{An}})$
			by Lemma~\ref{lem:one_point_negations}. As in the preceding proof,
			$\jump{\mathcal{H}_1}^{N_{\mathrm{id}}}=\emptyset$ in \OneIdMark and
			$\jump{\mathcal{J}_1}^{N_{\mathrm{cl}}}=\emptyset$ in \OneClMark.
			Hence \OneIdMark is a model of $L^1_1+(\mathrm{DT}_{\mathrm{An}})$,
			and \OneClMark is a model of
			$\mathbf N+(\mathrm{DNE})+(\mathrm{ECQ}^{\top})+(\mathrm{DT}_{\mathrm{An}})$.
			Each of these logics contains $L^1+(\mathrm{DT}_{\mathrm{An}})$. Consequently, $\nvdash_{L^1+(\mathrm{DT}_{\mathrm{An}})}\mathcal{H}_1$ and $\nvdash_{L^1+(\mathrm{DT}_{\mathrm{An}})}\mathcal{J}_1$.
			
			\item \hypertarget{step:dt-ii}{}\emph{Failure of \EP\ in $L^1+(\mathrm{DT}_{\mathrm{An}})$.}
			We work in model \TwoBotMark.
			\begin{enumerate}[label=\textup{(\alph*)},leftmargin=*,itemsep=0.35em]
				\item \hypertarget{step:dt-iia}{}\emph{Locality and the propositional schemata.}
				Since $\tau=\{\emptyset,X\}$, $\operatorname{Int}$ is the identity and every value is $\emptyset$ or $X$. As in Lemma~\ref{lem:one_point_negations} for $N_{\bot}$, $\mathcal M$ satisfies locality, $(\mathrm{An}^{-})^I$ and $\SecondDisjMath^I$; these conditions depend only on the topology and the negation function. Moreover, $N_{\bot}(N_{\bot}(U))=\emptyset\subseteq U$ and $N_{\bot}(X)=\emptyset$,
				so $\mathcal M$ also satisfies $(\mathrm{DNE})^I$ and $(\mathrm{ECQ}^{\top})^I$.
				
				\item \hypertarget{step:dt-iib}{}\emph{Validity of $(\mathrm{DT}_{\mathrm{An}})$.}
				With $N_{\bot}$ as the negation function, we have $R^I(U)=X\setminus(X\setminus U)=U$ for every $U\in\tau$.
				For a family $(U_d)_{d\in D'}$ of open sets, put $V\coloneqq\bigcap_{e\in D'}U_e$. Then the expression on the left-hand side of the equality defining $(\mathrm{DT}_{\mathrm{An}})^I$ in Definition~\ref{def:topological_conditions} is $\bigcup_{d\in D'}\bigl((X\setminus U_d)\cup V\bigr)$.
				If $V=X$, this union is $X$. Otherwise some $U_{d_0}=\emptyset$,
				and the union contains $X\setminus U_{d_0}=X$. Thus $\mathcal M$
				satisfies $(\mathrm{DT}_{\mathrm{An}})^I$. By
				\hyperlink{step:dt-iia}{(a)}, it also satisfies $(\mathrm{DNE})^I$
				and $(\mathrm{ECQ}^{\top})^I$. Every generating axiom instance of
				$\mathbf N+(\mathrm{DNE})+(\mathrm{ECQ}^{\top})+(\mathrm{DT}_{\mathrm{An}})$
				is therefore valid in $\mathcal M$. Since the rules preserve validity,
				$\mathcal M$ is a model of this logic and hence of its sublogic
				$L^1+(\mathrm{DT}_{\mathrm{An}})$.
				
				\item \hypertarget{step:dt-iic}{}\emph{Refutation of each candidate instance $\mathcal W_b$.}
				Fix a free variable $b$. Substituting $b$ for $x$ in the matrix of $\mathcal C_P$
				gives $\mathcal W_b$. For every assignment $s$ with $s(b)=\alpha$,
				\[
				\begin{aligned}
					\jump{R(P(b))}_s&=R^I(X)=X,\\
					\jump{\forall yR(P(y))}_s&=R^I(X)\cap R^I(\emptyset)=\emptyset,\\
					\jump{\mathcal{W}_b}_s&=\operatorname{Int}\bigl((X\setminus X)\cup\emptyset\bigr)=\emptyset\neq X.
				\end{aligned}
				\]
				Hence $\nvdash_{L^1+(\mathrm{DT}_{\mathrm{An}})}\mathcal{W}_b$
				for every $b$. The formula $\mathcal{C}_P$ is an axiom instance,
				so \EP\ fails in $L^1+(\mathrm{DT}_{\mathrm{An}})$.
			\end{enumerate}
			
			\item \emph{Failure of \DP\ and \EP\ in $L^2_2$.}
			Recall from Definition~\ref{def:new_aux_logics} that
			$L^2_2=\mathbf N+(\mathrm{An}^{-})+\SecondDisjMath+(\mathrm{DT}_{\mathrm{An}})$.
			\begin{enumerate}[label=\textup{(\alph*)},leftmargin=*,itemsep=0.35em]
				\item \emph{Validity of the additional schemata of $L^2_2$ in model \TwoBotMark.}
				By \hyperlink{step:dt-iia}{(ii)(a)} and \hyperlink{step:dt-iib}{(ii)(b)},
				$\mathcal M$ satisfies $(\mathrm{An}^{-})^I$, $\SecondDisjMath^I$,
				and $(\mathrm{DT}_{\mathrm{An}})^I$. Hence $\mathcal M$ is a model of $L^2_2$.
				
				\item \emph{Failure of \DP\ in $L^2_2$.}
				By Lemma~\ref{lem:one_point_negations}, models \OneBotMark and \OneTopMark
				both validate $(\mathrm{An}^{-})$ and $(\mathrm{DT}_{\mathrm{An}})$.
				Model \OneBotMark also validates $\SecondDisjMath$.
				In \OneTopMark, $N_{\top}(N_{\top}(X))=X$, so the first disjunct
				of every $\SecondDisjMath$ instance has the value $X$. Thus both are models of $L^2_2$.
				The disjunction $\mathcal{H}_2\lor\mathcal{H}_1$ is a $\SecondDisjMath$ instance.
				Its first disjunct has the value $\emptyset$ in \OneBotMark, and its
				second disjunct has the value $\emptyset$ in \OneTopMark, since
				$v_0(q)=\emptyset$. Hence neither disjunct is provable in $L^2_2$,
				so \DP\ fails in $L^2_2$.
				
				\item \emph{Refutation of the instances $\mathcal W_b$ in $L^2_2$.}
				By \hyperlink{step:dt-iic}{(ii)(c)}, for every free variable $b$ and every assignment $s$ with $s(b)=\alpha$, we have $\jump{\mathcal{W}_b}_s=\emptyset\neq X$ in model \TwoBotMark.
				Hence $\nvdash_{L^2_2}\mathcal{W}_b$ for every $b$, whereas $\vdash_{L^2_2}\mathcal{C}_P$ by $(\mathrm{DT}_{\mathrm{An}})$.
			\end{enumerate}
			
			\item \hypertarget{step:dt-iv}{}\emph{Failure of \EP\ in $\mathbf N+(\mathrm{DNE})+(\mathrm{DT}_{\mathrm{An}})$ and $\mathbf N+(\mathrm{An}^{-})+(\mathrm{DT}_{\mathrm{An}})$.}
			By \hyperlink{step:dt-iia}{(ii)(a)} and \hyperlink{step:dt-iib}{(ii)(b)},
			model \TwoBotMark satisfies $(\mathrm{DNE})^I$, $(\mathrm{An}^{-})^I$,
			and $(\mathrm{DT}_{\mathrm{An}})^I$. It is therefore a model of both
			$\mathbf N+(\mathrm{DNE})+(\mathrm{DT}_{\mathrm{An}})$ and
			$\mathbf N+(\mathrm{An}^{-})+(\mathrm{DT}_{\mathrm{An}})$.
			Each logic proves the axiom instance $\mathcal{C}_P$.
			For every $b$, part \hyperlink{step:dt-iic}{(ii)(c)} gives an assignment
			under which $\mathcal{W}_b$ has the value $\emptyset$ in this model.
			Thus \EP\ fails in both $\mathbf N+(\mathrm{DNE})+(\mathrm{DT}_{\mathrm{An}})$
			and $\mathbf N+(\mathrm{An}^{-})+(\mathrm{DT}_{\mathrm{An}})$.
		\end{enumerate}
		
	\end{proof}
	
	\section{Proof-Theoretic Establishments of Constructivity}\label{sec:proof_theoretic_establishments}
	In this section we prove \DP and \EP for several logics by a variant of Kleene's slash relation (cf. \cite{kleene}, \cite[p.~42]{colacito2016minimal}, \cite[\S3.5.7]{troelstra1988constructivism}). Throughout, $L$ denotes a super-$\mathbf N$ predicate logic.
	
	\begin{definition}[Local Slash Relation]\label{def:slash_relation}
		Let $\Gamma$ be any set of formulae. The slash relation $\Gamma\mid_LA$ is defined by induction on the construction of $A$:
		\begin{enumerate}
			\item When $A$ is an atomic formula $B$: $\Gamma \mid_L B \iff \Gamma \vdash_L B$
			
			\item $\Gamma \mid_L B \land C \iff \Gamma \mid_L B \text{ and } \Gamma \mid_L C$
			
			\item $\Gamma \mid_L B \lor C \iff \Gamma \mid_L B \text{ or } \Gamma \mid_L C$
			
			\item $\Gamma \mid_L B \to C \iff (\Gamma \mid_L B \implies \Gamma \mid_L C) \text{ and } \Gamma \vdash_L B \to C$
			
			\item $\Gamma \mid_L \neg B \iff \Gamma \vdash_L \neg B$
			
			\item $\Gamma \mid_L \forall x B(x) \iff \Gamma \vdash_L \forall x B(x) \text{ and for each free variable } a,\ \Gamma \mid_L B(a)$
			
			\item $\Gamma \mid_L \exists x B(x) \iff \text{for some free variable } a, \Gamma \mid_L B(a)$
		\end{enumerate}
		Since free and bound variables are distinct, the variable $a$ in $B(a)$ is never bound.
	\end{definition}
	
	\begin{definition}[Global Slash Relation $\Gamma \parallel_L A$]\label{def:global_realizability}
		For any formula $A$ and any set $\Gamma$ of formulae, write
		$\operatorname{FV}(\Gamma)\coloneqq\bigcup_{D\in\Gamma}\operatorname{FV}(D)$, and let
		$\operatorname{Fix}(\Gamma)$ consist of all simultaneous free-variable
		maps $\sigma\colon\mathit{Var}\to\mathit{Var}$ which fix every member of
		$\operatorname{FV}(\Gamma)$. We write $\Gamma\parallel_L A$ if $\Gamma\mid_L A^\sigma$ for every $\sigma\in\operatorname{Fix}(\Gamma)$.
	\end{definition}
	
	The local slash relation implies derivability from the same premises.
	
	\begin{lemma}\label{lem:realizability_provability}
		For any formula $A$ and any set $\Gamma$ of formulae, if $\Gamma \mid_L A$, then $\Gamma \vdash_L A$.
	\end{lemma}
	\begin{proof}
		The proof is by induction on the complexity of $A$; in particular, the base cases of atomic formulae and negated formulae $\neg B$ hold by Definition~\ref{def:slash_relation}(1) and~(5).
	\end{proof}
	
	\begin{corollary}\label{cor:global_realizability_provability}
		For any formula $A$ and any set $\Gamma$ of formulae, if $\Gamma \parallel_L A$, then $\Gamma \vdash_L A$.
	\end{corollary}
	\begin{proof}
		Since $\mathrm{id}\in\operatorname{Fix}(\Gamma)$,
		$\Gamma\parallel_L A$ implies
		$\Gamma\mid_L A^{\mathrm{id}}$, that is,
		$\Gamma\mid_L A$. Lemma~\ref{lem:realizability_provability}
		therefore yields $\Gamma\vdash_L A$.
	\end{proof}
	
	For Harrop formulae, the converse of Lemma~\ref{lem:realizability_provability} also holds. We recall their inductive definition (cf. \cite[p.~143]{troelstra1988constructivism}).
	
	\begin{definition}[Harrop Formulae]\label{def:harrop_formulae}
		The set of Harrop formulae is defined inductively as follows:
		\begin{enumerate}
			\item Any atomic formula is a Harrop formula.
			\item Any formula of the form $\neg A$ is a Harrop formula.
			\item If $B$ and $C$ are Harrop formulae, then $B \land C$ and $\forall x B(x)$ are Harrop formulae.
			\item If $C$ is a Harrop formula, then for any formula $B$, $B \to C$ is a Harrop formula.
		\end{enumerate}
	\end{definition}
	
	\begin{lemma}\label{lem:harrop_slash}
		For any set of formulae $\Gamma$ and any Harrop formula $H$, if $\Gamma \vdash_L H$, then $\Gamma \mid_L H$.
	\end{lemma}
	
	\begin{proof}
		The proof is by induction on the complexity of the Harrop formula $H$; in particular, the cases of atomic formulae and negated formulae $\neg A$ follow from Definition~\ref{def:slash_relation}(1) and~(5).
	\end{proof}
	
	The following theorem is the main tool of this section.
	
	\begin{theorem}\label{thm:strict_preservation}
		Let $L$ be any of the following six super-$\mathbf N$
		predicate logics:
		\[
		\begin{gathered}
			\mathbf N,\qquad \mathbf N+(\mathrm{DNE}),\qquad
			\mathbf N+(\mathrm{DNE})+(\mathrm{ECQ}),\\
			\mathbf N+(\mathrm{An}^{-}),\qquad
			\mathbf N+(\mathrm{An}^{-})+(\mathrm{DNT}),\qquad
			\mathbf N+(\mathrm{An}^{-})+(\mathrm{ECQ}^{\top}).
		\end{gathered}
		\]
		For every formula $F$ and every simultaneous substitution
		$\sigma\colon\mathit{Var}\to\mathit{Var}$ of free variables, if $\vdash_L F$, then $\emptyset\mid_L F^\sigma$.
		Consequently, $\vdash_L F$ implies
		$\emptyset\parallel_L F$.
	\end{theorem}
	\begin{proof}
		Choose a deduction of $F$ from the generating axioms of $L$ with no premises. Write $F_1,\ldots,F_m$ for its successive formulae, with $F_m\equiv F$. By Definition~\ref{def:foundational_axioms}, the dependency set of every line is empty. We prove by induction on the line
		index $i$ that, for every $\sigma\colon\mathit{Var}\to\mathit{Var}$,
		\begin{equation}\label{eq:strict_slash_invariant}
			\vdash_L F_i^\sigma
			\quad\text{and}\quad
			\emptyset\mid_L F_i^\sigma.
		\end{equation}
		Simultaneous substitutions are capture-free.
		\begin{enumerate}[label=\textup{(\roman*)},leftmargin=*,itemsep=0.5em]
			\item \emph{Base cases.}
			Every axiom remains an axiom instance after a permitted
			simultaneous free-variable substitution, giving the provability
			part of~\eqref{eq:strict_slash_invariant}. Its slash relation part is verified as follows.
			\begin{itemize}[leftmargin=*,itemsep=0.25em]
				\item \emph{Positive propositional and quantifier axioms.}
				The standard preservation check for ($\mathrm{A1}$)--($\mathrm{A8}$) and
				($\mathrm{Q1}$)--($\mathrm{Q4}$) is that of
				Troelstra--van Dalen~\cite[Chapter~3, \S5, Theorem~5.9]{troelstra1988constructivism}.
				\item \emph{Negation congruence ($\mathrm{N}$).}
				If $\emptyset\mid_L A\leftrightarrow B$, then $\vdash_L A\leftrightarrow B$ by Lemma~\ref{lem:realizability_provability}, and so $\vdash_L\neg A\leftrightarrow\neg B$ by ($\mathrm{N}$) and (MP).
				Since $\neg A\leftrightarrow\neg B$ is a Harrop formula, $\emptyset\mid_L\neg A\leftrightarrow\neg B$ follows by
				Lemma~\ref{lem:harrop_slash}. This verifies the implication
				clause for ($\mathrm{N}$).
				\item \emph{The axioms $(\mathrm{An}^{-})$ and $(\mathrm{DNT})$.}
				For $(\mathrm{An}^{-})$, suppose $\emptyset\mid_L A\to\neg A$. Then $\vdash_L A\to\neg A$ by Lemma~\ref{lem:realizability_provability}, and so $\vdash_L\neg B\to\neg A$ by the axiom and (MP). If moreover $\emptyset\mid_L\neg B$, then $\vdash_L\neg B$, and so $\vdash_L\neg A$ by (MP), which yields $\emptyset\mid_L\neg A$. Hence $\emptyset\mid_L\neg B\to\neg A$.
				Each instance of $(\mathrm{DNT})$ is a Harrop formula and an axiom of $L$; hence it satisfies the slash relation by Lemma~\ref{lem:harrop_slash}.
				\item \emph{The axioms $(\mathrm{DNE})$, $(\mathrm{ECQ})$, and
					$(\mathrm{ECQ}^{\top})$.}
				These axioms occur only when $L$ is $\mathbf N+(\mathrm{DNE})$, $\mathbf N+(\mathrm{DNE})+(\mathrm{ECQ})$ or $\mathbf N+(\mathrm{An}^{-})+(\mathrm{ECQ}^{\top})$; let $L$ be one of these three logics. By Lemma~\ref{lem:one_point_negations}, model \OneBotMark validates $(\mathrm{DNE})$, $(\mathrm{An}^{-})$, $(\mathrm{ECQ})$ and $(\mathrm{ECQ}^{\top})$, so it is a model of $L$. In that model every negated formula has the value
				$\emptyset$. Soundness gives $\nvdash_L\neg G$ for every formula $G$.
				Thus neither $\emptyset\mid_L\neg\neg A$ nor $\emptyset\mid_L\neg(A\to A)$ holds. Likewise $\emptyset\mid_L A\land\neg A$ cannot hold.
				The implications in these axiom instances satisfy their slash relation
				condition vacuously; their provability is provided by the axiom.
			\end{itemize}
			\item \emph{Induction cases.}
			\begin{itemize}[leftmargin=*,itemsep=0.35em]
				\item \emph{\textnormal{(MP)}.}
				If $F_i$ follows from $G$ and $G\to F_i$, the
				induction hypotheses for the same $\sigma$ give $\emptyset\mid_L G^\sigma$ and $\emptyset\mid_L G^\sigma\to F_i^\sigma$.
				Hence $\emptyset\mid_L F_i^\sigma$ by the implication clause of the slash relation,
				and $\vdash_L F_i^\sigma$ follows by (MP).
				\item \emph{\textnormal{(Gen)}.}
				Suppose that $F_i\equiv\forall xH(x)$ is obtained by (Gen) from an earlier line $F_j\equiv H(a)$, where $j<i$. Fix a substitution $\sigma$. We must prove $\vdash_L(\forall xH(x))^\sigma$ and $\emptyset\mid_L(\forall xH(x))^\sigma$.
				Write $(\forall xH(x))^\sigma\equiv\forall xK(x)$.
				The matrix $K(x)$ is obtained from $H(a)$ by simultaneously replacing
				each occurrence of $a$ by $x$ and each occurrence of every other free
				variable $u$ by $\sigma(u)$. Here $x$ is the bound variable chosen
				fresh in the original application of (Gen). For each free variable $b$,
				define a free-variable substitution $\rho_b$ by
				\[
				\rho_b(u)=
				\begin{cases}
					b,&u=a,\\
					\sigma(u),&u\ne a.
				\end{cases}
				\]
				Then the instance $K(b)$ is precisely $H(a)^{\rho_b}$, even when
				$b=\sigma(u)$ for some free parameter $u\ne a$.
				
				Choose a free variable $c\notin\{\sigma(u):u\in \operatorname{FV}(H(a))\setminus\{a\}\}$.
				The induction hypothesis applied to $\rho_c$ gives $\vdash_L K(c)$.
				The occurrences of $c$ in $K(c)$ are exactly the positions occupied by
				$x$ in $K(x)$. Since the dependency set is empty, (Gen) on $c$ gives $\vdash_L\forall xK(x)$.
				For every free variable $b$, the induction hypothesis applied to $\rho_b$ also gives $\emptyset\mid_L H(a)^{\rho_b}$, that is, $\emptyset\mid_L K(b)$.
				By the universal
				clause of Definition~\ref{def:slash_relation}, we obtain
				$\emptyset\mid_L\forall xK(x)$, as required.
			\end{itemize}
		\end{enumerate}
		The base and induction cases establish~\eqref{eq:strict_slash_invariant} for every line.
		For the last line $F$ this yields
		$\emptyset\mid_LF^\sigma$ for every $\sigma$.
		Since $\operatorname{Fix}(\emptyset)$ contains all such
		substitutions, the definition of the global slash relation
		also gives $\emptyset\parallel_LF$.
	\end{proof}
	
	As a consequence of this preservation theorem, we establish the constructivity properties for several specific logical systems.
	
	\begin{corollary}\label{cor:auxiliary_constructivity}
		Each of the following six super-$\mathbf N$ predicate logics has
		both \DP\ and \EP.
		\[
		\begin{gathered}
			\mathbf N,\qquad
			\mathbf N+(\mathrm{DNE}),\qquad
			\mathbf N+(\mathrm{DNE})+(\mathrm{ECQ}),\\
			\mathbf N+(\mathrm{An}^{-}),\qquad
			\mathbf N+(\mathrm{An}^{-})+(\mathrm{DNT}),\qquad
			\mathbf N+(\mathrm{An}^{-})+(\mathrm{ECQ}^{\top}).
		\end{gathered}
		\]
	\end{corollary}
	\begin{proof}
		For each of these logics $L$, applying Theorem~\ref{thm:strict_preservation}
		with the identity substitution shows that $\vdash_LF$ implies $\emptyset\mid_LF$.
		\begin{enumerate}[label=\textup{(\roman*)},leftmargin=*,itemsep=0.25em]
			\item \emph{\DP.}
			If $\vdash_L A\lor B$, then $\emptyset\mid_L A\lor B$. By the disjunction clause of the slash relation, $\emptyset\mid_L A$ or $\emptyset\mid_L B$, and hence $\vdash_L A$ or $\vdash_L B$ by Lemma~\ref{lem:realizability_provability}.
			\item \emph{\EP.}
			If $\vdash_L\exists xF(x)$, then $\emptyset\mid_L\exists xF(x)$. By the existential clause, $\emptyset\mid_LF(b)$ for some free variable $b$, and hence $\vdash_LF(b)$ by Lemma~\ref{lem:realizability_provability}.
		\end{enumerate}
	\end{proof}
	
	To establish the constructivity properties for logics containing disjunctive axiom schemata, we must analyze their behavior as intersection logics.
	
	\begin{lemma}
		\label{lem:our_Z_intersection}
		Let $L'$ and $L''$ be super-$\mathbf N$ predicate logics.
		Suppose that $L'$ has \EP
		and that $L''$ proves every instance of $(\mathrm{Z})$.
		Then $L'\cap L''$ has \EP.
	\end{lemma}
	\begin{proof}
		Suppose that $\vdash_{L'\cap L''}\exists xF(x)$.
		Thus $\exists xF(x)$ is a theorem of both $L'$ and $L''$.
		By \EP\ in $L'$, choose a free variable $b$ such that $\vdash_{L'}F(b)$.
		
		In $L''$, apply (MP) to $\exists xF(x)$ and the instance
		$\exists xF(x)\to\forall yF(y)$ of $(\mathrm{Z})$ to obtain
		$\vdash_{L''}\forall yF(y)$. By ($\mathrm{Q1}$) and (MP), this theorem gives
		$\vdash_{L''}F(b)$ for the same $b$ chosen in $L'$.
		Hence $F(b)$ belongs to both logics, so $\vdash_{L'\cap L''}F(b)$.
		Thus $b$ is the witness required by \EP\ for this existential theorem.
	\end{proof}
	
	\begin{remark}[Witnesses in intersections]
		\label{rem:intersection_not_general}
		In the proof of Lemma~\ref{lem:our_Z_intersection}, the witness $b$ given by \EP\ of $L'$
		is also a witness in $L''$, since $L''$ proves $\forall yF(y)$ by $(\mathrm{Z})$.
		If $L''$ were only assumed to have \EP, it might give a different witness, and a witness occurring in $\exists xF(x)$ cannot be renamed without changing $F$;
		so \EP\ of $L''$ alone would not justify the use of the same witness. The same kind of hypothesis appears in Suzuki's construction for intermediate predicate logics:
		in the proof of~\cite[Theorem~3.1]{suzuki_2022}, the second component of the intersection proves $(\mathrm{Z})$,
		so the witness given by the first component also works in the second.
	\end{remark}
	
	\begin{corollary}\label{thm:new_intersection_ep}
		Both $L^1$ and $L^2$ have \EP.
	\end{corollary}
	\begin{proof}
		By Corollary~\ref{cor:auxiliary_constructivity}, Lemma~\ref{lem:our_Z_intersection} applies to $L'\coloneqq\mathbf N+(\mathrm{DNE})+(\mathrm{ECQ}^{\top})$, $L''\coloneqq L^1_1$ and to $L'\coloneqq\mathbf{MQC}$, $L''\coloneqq L^2_1$. Note that $\mathbf N+(\mathrm{DNE})+(\mathrm{ECQ}^{\top})=\mathbf N+(\mathrm{DNE})+(\mathrm{ECQ})$ by Lemma~\ref{lem:ecqtop_equivalence} and $\mathbf{MQC}=\mathbf N+(\mathrm{An}^{-})+(\mathrm{DNT})$ by Lemma~\ref{lem:dnt_an_equivalence}.
	\end{proof}

	\begin{lemma}
		\label{lem:dt_in_MU}
		Let $L$ be either $\mathbf{MQC}$ or $L^{2}_{1}$.
		For every formula $\exists xF(x)$ and every free variable $b\notin \operatorname{FV}(\exists xF(x))$,
		we have $\vdash_L R(F(b))\to\forall yR(F(y))$.
		Consequently, $L$ proves every instance of
		$(\mathrm{DT}_{\mathrm{An}})$.
	\end{lemma}
	\begin{proof}
		Fix a formula $\exists xF(x)$ and a free variable $b\notin \operatorname{FV}(\exists xF(x))$.
		\begin{enumerate}[label=\textup{(\roman*)},
			leftmargin=*,itemsep=0.35em]
			\item \emph{The case $L=\mathbf{MQC}$.}
			The formula $R(F(b))$ is an instance of $(\mathrm{An})$, so $\vdash_L R(F(b))$.
			Applying (Gen) to $b$, we have $\vdash_L\forall yR(F(y))$.
			By ($\mathrm{A1}$) and (MP), we have $\vdash_L R(F(b))\to\forall yR(F(y))$.
			
			\item \emph{The case $L=L^{2}_{1}$.}
			By ($\mathrm{Q3}$), we have $\vdash_L R(F(b))\to\exists xR(F(x))$, and $\exists xR(F(x))\to\forall yR(F(y))$ is an instance of $(\mathrm{Z})$.
			Hence $\vdash_L R(F(b))\to\forall yR(F(y))$.
		\end{enumerate}
		In each case, ($\mathrm{Q3}$) applied to this
		implication gives $\vdash_L\exists x\bigl(R(F(x))\to\forall yR(F(y))\bigr)$.
	\end{proof}
	
	\begin{corollary}
		\label{cor:l2_dt_redundant}
		$L^{2}+(\mathrm{DT}_{\mathrm{An}})=L^{2}$.
	\end{corollary}
	\begin{proof}
		By Lemma~\ref{lem:dt_in_MU}, every $(\mathrm{DT}_{\mathrm{An}})$
		instance belongs to both $\mathbf{MQC}$ and $L^{2}_{1}$, hence to their
		intersection $L^{2}$. Adding its instances therefore does
		not enlarge that logic.
	\end{proof}

	\begin{theorem}
		\label{thm:dt_an_dp}
		Both $\mathbf N+(\mathrm{DNE})+(\mathrm{DT}_{\mathrm{An}})$ and $\mathbf N+(\mathrm{An}^{-})+(\mathrm{DT}_{\mathrm{An}})$ have \DP.
	\end{theorem}
	\begin{proof}
		Let $L_0$ be $\mathbf N+(\mathrm{DNE})$ or $\mathbf N+(\mathrm{An}^{-})$, and let $L\coloneqq L_0+(\mathrm{DT}_{\mathrm{An}})$.
		Suppose that $\vdash_L A\lor B$.
		We show that $\vdash_L A$ or $\vdash_L B$.
		
		Enumerate all instances of
		$(\mathrm{DT}_{\mathrm{An}})$, including
		those containing free parameters, as $C_1,C_2,\ldots$,
		where
		\[
		C_k\coloneqq\exists x_k E_k(x_k),\qquad
		E_k(b)\coloneqq R(F_k(b))\to\forall y_k R(F_k(y_k))
		\qquad(k\geq 1).
		\]
		Here $b$ is a free variable. To obtain $E_k(b)$ from the matrix of $C_k$,
		replace each occurrence of $x_k$ bound by the outer existential quantifier
		with $b$. All other parameters retain their names.
		Inductively choose pairwise distinct
		free variables $b_1,b_2,\ldots$ such that
		\begin{equation}
			\label{eq:dt_fresh_witnesses}
			b_k\notin
			\operatorname{FV}(A\lor B)
			\cup
			\bigcup_{j=1}^{k}\operatorname{FV}(C_j)
			\cup
			\{b_1,\ldots,b_{k-1}\},
		\end{equation}
		and define $\Gamma_*\coloneqq\{E_k(b_k):k\geq 1\}$.
		
		We show $\Gamma_*\mid_L C_k$ for every $k\geq 1$.
		Since $R(F_k(y_k))$ is a Harrop formula, so is $E_k(b_k)$.
		As $\Gamma_*\vdash_L E_k(b_k)$, Lemma~\ref{lem:harrop_slash} gives $\Gamma_*\mid_L E_k(b_k)$.
		The existential clause of the slash
		relation therefore gives $\Gamma_*\mid_L C_k$.
		
		Next, we prove the following statement by
		induction on a deduction of $G$ from the
		generating axioms of $L$ with no premises:
		\begin{equation}
			\label{eq:dt_strong_invariant}
			\text{if }\vdash_L G,\text{ then }
			\Gamma_*\mid_L G^\sigma
			\text{ for every }
			\sigma\colon\mathit{Var}\to\mathit{Var}.
		\end{equation}
		Note that the substitution $\sigma$ acts only
		on the conclusion $G$, not on
		$\Gamma_*$.
		\begin{itemize}[
			leftmargin=*,
			itemsep=0.4em
			]
			\item \emph{Axiom cases.}
			Consider first the axioms
			($\mathrm{A1}$)--($\mathrm{A8}$), ($\mathrm{Q1}$)--($\mathrm{Q4}$), and ($\mathrm{N}$).
			Their substituted instances
			satisfy the slash relation clauses
			by the positive and Harrop slash
			lemmas used in
			Theorem~\ref{thm:strict_preservation}.
			
			We next verify the additional
			negation axioms.
			Consider the one-point model
			\OneBotMark.
			Its individual domain has exactly
			one element. Consequently, for
			every $k\geq 1$, the antecedent $R(F_k(b_k))$ and the consequent
			$\forall y_k R(F_k(y_k))$ of $E_k(b_k)$ have the same value, and so $E_k(b_k)$ has the value $X$.
			Thus every member of $\Gamma_*$
			has the value $X$ in this model.
			Model \OneBotMark is a model of $L$, whereas
			every formula of the form $\neg H$
			has the value $\emptyset$ in it. By soundness,
			$\Gamma_*\nvdash_L\neg H$ for every formula $H$.
			
			Suppose that $L_0=\mathbf N+(\mathrm{DNE})$.
			The antecedent of an instance $\neg\neg H\to H$
			of $(\mathrm{DNE})$ is $\neg\neg H$.
			If $\Gamma_*\mid_L\neg\neg H$, then the
			negation clause of the slash relation gives $\Gamma_*\vdash_L\neg\neg H$,
			contradicting the preceding
			nonderivability statement.
			Consequently the antecedent of the implication slash clause never holds. Since $\Gamma_*\vdash_L\neg\neg H\to H$ by the axiom of $L$, both conditions in the definition are satisfied, that is, $\Gamma_*\mid_L\neg\neg H\to H$.
			
			Suppose instead that $L_0=\mathbf N+(\mathrm{An}^{-})$.
			An instance of $(\mathrm{An}^{-})$
			has the form $(H\to\neg H)\to(\neg K\to\neg H)$.
			If $\Gamma_*\mid_L\neg K$, then $\Gamma_*\vdash_L\neg K$,
			again a contradiction.
			If $\Gamma_*\mid_L H\to\neg H$, then Lemma~\ref{lem:realizability_provability} and the axiom $(\mathrm{An}^{-})$ give $\Gamma_*\vdash_L\neg K\to\neg H$. The inner implication satisfies the slash relation because its antecedent $\neg K$ cannot satisfy it. Hence both implication clauses give $\Gamma_*\mid_L(H\to\neg H)\to(\neg K\to\neg H)$.
			
			Finally, let $C$ be an instance
			of $(\mathrm{DT}_{\mathrm{An}})$.
			For every free-variable
			substitution $\sigma$, the
			formula $C^\sigma$ is also an
			instance of
			$(\mathrm{DT}_{\mathrm{An}})$.
			Hence $C^\sigma\equiv C_k$
			for some $k\geq 1$.
			As shown above, $\Gamma_*\mid_L C_k$,
			and therefore $\Gamma_*\mid_L C^\sigma$.
			
			\item \emph{\textnormal{(MP)}.}	Suppose that $G$ follows by
			(MP) from $H$ and $H\to G$.
			Fix an arbitrary substitution
			$\sigma$.
			By the induction hypotheses, $\Gamma_*\mid_L H^\sigma$ and $\Gamma_*\mid_L(H\to G)^\sigma$.
			Since $(H\to G)^\sigma\equiv H^\sigma\to G^\sigma$,
			the implication clause of the
			slash relation yields $\Gamma_*\mid_L G^\sigma$.
			
			\item \emph{\textnormal{(Gen)}.} Suppose that an application of
			(Gen) derives $\forall xH(x)$
			from $H(a)$, where $a$ is the
			free variable generalized.
			All other free variables of
			$H(a)$ remain unchanged.
			Fix an arbitrary substitution $\sigma\colon\mathit{Var}\to\mathit{Var}$.
			For every free variable $c$,
			define another substitution
			$\rho_c$ by
			\[
			\rho_c(b)\coloneqq
			\begin{cases}
				c,&b=a,\\
				\sigma(b),&b\neq a.
			\end{cases}
			\]
			The induction hypothesis applied
			to $\rho_c$ gives $\Gamma_*\mid_L H(a)^{\rho_c}$ for every $c\in\mathit{Var}$.
			Moreover, since the deduction
			has no assumptions, (Gen) gives $\vdash_L\forall xH(x)$.
			By Lemma~\ref{lem:theorem_substitution}, $\vdash_L(\forall xH(x))^\sigma$, and hence $\Gamma_*\vdash_L(\forall xH(x))^\sigma$.
			These are precisely the
			conditions required by the
			universal clause of the slash
			relation. Therefore $\Gamma_*\mid_L(\forall xH(x))^\sigma$.
			
			No application of (Gen) under
			the assumptions in $\Gamma_*$
			is involved. In Corollary~\ref{cor:auxiliary_constructivity},
			the slash relation is used with the empty set of assumptions,
			so no free-variable restriction arises from assumptions there.
			Here $\Gamma_*$ is not empty, but the induction is on a proof
			without assumptions, and the universal slash clause is
			established using the induction hypothesis for every $\rho_c$
			and the theorem substitution lemma, without applying (Gen)
			to a deduction from $\Gamma_*$.
		\end{itemize}
		This completes the induction and
		proves~\eqref{eq:dt_strong_invariant}.
		
		By assumption, $\vdash_L A\lor B$.
		Applying~\eqref{eq:dt_strong_invariant}
		with the identity substitution gives $\Gamma_*\mid_L A\lor B$.
		By the disjunction clause, $\Gamma_*\mid_L A$ or $\Gamma_*\mid_L B$.
		Since the slash relation implies
		derivability, $\Gamma_*\vdash_L A$ or $\Gamma_*\vdash_L B$.
		Choose $G\in\{A,B\}$ such that $\Gamma_*\vdash_L G$.
		By finitariness of deductions,
		there exist indices $k_1<k_2<\cdots<k_m$
		such that $\Delta_m\vdash_L G$,
		where $\Delta_r\coloneqq\{E_{k_j}(b_{k_j}):1\leq j\leq r\}$ for $0\leq r\leq m$;
		in particular, $\Delta_0=\emptyset$.
		If $m=0$, then $\vdash_L G$.
		Otherwise, we can eliminate the assumptions successively by the Deduction Theorem and $(\mathrm{DT}_{\mathrm{An}})$ in $L$.
		
		We show that $\Delta_r\vdash_L G$ implies $\Delta_{r-1}\vdash_L G$ for every $r$ with $1\leq r\leq m$.
		Fix such an $r$,
		and assume $\Delta_r\vdash_L G$.
		Since $\Delta_r=\Delta_{r-1}\cup\{E_{k_r}(b_{k_r})\}$,
		the deduction theorem gives $\Delta_{r-1}\vdash_L E_{k_r}(b_{k_r})\to G$.
		By~\eqref{eq:dt_fresh_witnesses}, we have $b_{k_r}\notin \operatorname{FV}(\Delta_{r-1})\cup \operatorname{FV}(C_{k_r})\cup \operatorname{FV}(G)$.
		In particular, the side condition
		of (Gen) is satisfied.
		Choose a bound variable $z$, distinct from $x_{k_r}$,
		occurring neither in $E_{k_r}(b_{k_r})$ nor in $G$.
		Generalizing $b_{k_r}$ with $z$, we have $\Delta_{r-1}\vdash_L\forall z(E_{k_r}(z)\to G)$,
		and so $\Delta_{r-1}\vdash_L\exists zE_{k_r}(z)\to G$ by ($\mathrm{Q4}$).
		Since $\vdash_{\mathbf N}C_{k_r}\to\exists zE_{k_r}(z)$ by ($\mathrm{Q3}$), (Gen) and ($\mathrm{Q4}$),
		we obtain $\Delta_{r-1}\vdash_L C_{k_r}\to G$.
		Since $C_{k_r}$ is an instance of
		$(\mathrm{DT}_{\mathrm{An}})$, we have $\vdash_L C_{k_r}$.
		Thus (MP) yields $\Delta_{r-1}\vdash_L G$.
		
		Repeating this argument for
		$r=m,m-1,\ldots,1$ gives $\Delta_0\vdash_L G$.
		Since $\Delta_0=\emptyset$, we have $\vdash_L G$.
		As $G\in\{A,B\}$, we conclude that $\vdash_L A$ or $\vdash_L B$.
	\end{proof}

	\begin{remark}[Scope of the proof]\label{rem:dt_gen_scope}
		In the definition of $\Gamma_*\parallel_L G$, the substitutions fix every free
		variable occurring in $\Gamma_*$. The (Gen) step uses~\eqref{eq:dt_strong_invariant},
		which covers arbitrary substitutions. 
	\end{remark}
	
	\section{Strict Separations below Classical and Minimal Predicate Logic}\label{sec:strict_separations}
	
	In this section we prove strict inclusions and incomparability results among the logics studied in the preceding sections.
	
	\begin{proposition}\label{prop:dne_branch}
		The following inclusions are strict:
		\begin{subequations}\label{eq:dne_strict_chains}
			\begin{gather}
				\mathbf N\subsetneq\mathbf N+(\mathrm{DNE})\subsetneq L^{1}\subsetneq L^{1}+(\mathrm{DT}_{\mathrm{An}})\subsetneq\mathbf{CQC},\label{eq:dne_chain_main}\\
				\mathbf N+(\mathrm{DNE})\subsetneq\mathbf N+(\mathrm{DNE})+(\mathrm{DT}_{\mathrm{An}})\subsetneq L^{1}+(\mathrm{DT}_{\mathrm{An}}),\label{eq:dne_chain_drinker}\\
				L^1\subsetneq\mathbf N+(\mathrm{DNE})+(\mathrm{ECQ}^{\top})\subsetneq\mathbf{CQC}.\label{eq:dne_chain_ecq}
			\end{gather}
		\end{subequations}
		Moreover, $L^1$ and $\mathbf N+(\mathrm{DNE})+(\mathrm{DT}_{\mathrm{An}})$ are incomparable, and $\mathbf N+(\mathrm{DNE})+(\mathrm{ECQ}^{\top})$ and $L^1+(\mathrm{DT}_{\mathrm{An}})$ are incomparable.
	\end{proposition}
	\begin{proof}
		\noindent\eqref{eq:dne_chain_main}.\quad
		By the definitions and the classical validity of $(\mathrm{DT}_{\mathrm{An}})$, each logic in~\eqref{eq:dne_chain_main} is included in the next one.
		These inclusions are strict for the following reasons.
		\begin{enumerate}[label=\textup{(\alph*)},leftmargin=*,itemsep=0.3em]
			\item By Lemma~\ref{lem:one_point_negations}, model \OneTopMark is a model of $\mathbf N$, but $\jump{\neg\neg q\to q}=\operatorname{Int}((X\setminus X)\cup\emptyset)=\emptyset\neq X$ since $v_0(q)=\emptyset$. Hence $\nvdash_{\mathbf N}\neg\neg q\to q$, whereas $\neg\neg q\to q$ is an instance of $(\mathrm{DNE})$.
			\item $\mathbf N+(\mathrm{DNE})$ has \DP, while $L^1$
			does not (Corollary~\ref{cor:auxiliary_constructivity}
			and Theorem~\ref{thm:new_intersection_dp_failure}).
			\item $L^1$ has \EP, while
			$L^1+(\mathrm{DT}_{\mathrm{An}})$ does not
			(Corollary~\ref{thm:new_intersection_ep} and
			Theorem~\ref{thm:new_dt_both_failure}).
			\item By Lemma~\ref{lem:one_point_negations}, model \OneIdMark validates every theorem of
			$L^1+(\mathrm{DT}_{\mathrm{An}})$, but $\jump{\mathcal{H}_1}=\emptyset$ when $\jump q=\emptyset$.
			The refuted formula is classically valid.
		\end{enumerate}
		
		\noindent\eqref{eq:dne_chain_drinker}.\quad
		By construction, each logic in~\eqref{eq:dne_chain_drinker} is included in the next one.
		To show that the first inclusion is strict, we use the model \BranchMarkDef defined by $X=\{r,u_0,u_1\}$, $\tau=\{\emptyset,\{u_0\},\{u_1\},\{u_0,u_1\},X\}$, $D=\{d_0,d_1\}$, $N=N_{\bot}$, $v(P,d_0)=\{u_0\}$ and $v(P,d_1)=\{u_1\}$.
		All other predicate instances are valued $\emptyset$.
		Since $N=N_{\bot}$, this model satisfies locality, $(\mathrm{DNE})^I$ and $(\mathrm{ECQ}^{\top})^I$ by the computations in the proof of Lemma~\ref{lem:one_point_negations}(i), which do not depend on the space; hence it is a model of $\mathbf N+(\mathrm{DNE})+(\mathrm{ECQ}^{\top})$. Direct calculation of $R^I$ gives $R^I(\{u_0\})=\{u_0\}$ and $R^I(\{u_1\})=\{u_1\}$, since $\operatorname{Int}(X\setminus\{u_0\})=\{u_1\}$ and $\operatorname{Int}(X\setminus\{u_1\})=\{u_0\}$. Hence the value of $\forall yR(P(y))$ is $\{u_0\}\cap\{u_1\}=\emptyset$, and therefore
		\[
		\begin{aligned}
			\jump{\mathcal{C}_P}
			&=\bigcup_{d\in\{d_0,d_1\}}
			\operatorname{Int}\bigl((X\setminus R^I(v(P,d)))\cup\emptyset\bigr)\\
			&=\operatorname{Int}(X\setminus\{u_0\})\cup\operatorname{Int}(X\setminus\{u_1\})\\
			&=\{u_1\}\cup\{u_0\}=\{u_0,u_1\}\ne X.
		\end{aligned}
		\]
		Thus $\mathcal{C}_P\notin\mathbf N+(\mathrm{DNE})$.
		The second inclusion is strict because
		$\mathbf N+(\mathrm{DNE})+(\mathrm{DT}_{\mathrm{An}})$
		has \DP\ by Theorem~\ref{thm:dt_an_dp}, while
		$L^1+(\mathrm{DT}_{\mathrm{An}})$ lacks it by
		Theorem~\ref{thm:new_dt_both_failure}.
		
		\noindent\eqref{eq:dne_chain_ecq}.\quad
		By definition, $L^1\subseteq\mathbf N+(\mathrm{DNE})+(\mathrm{ECQ}^{\top})$.
		This inclusion is strict since the right-hand logic contains
		$(\mathrm{ECQ}^{\top})$, whose instance $\mathcal H_1$
		is obtained from the schema in
		\hyperref[def:extra_axioms]{Definition~\ref*{def:extra_axioms}}
		by setting $A=q$ and $B=q$, whereas model \OneIdMark of
		$L^1_1$ refutes an instance: $\jump{\mathcal{H}_1}=\emptyset$ when $\jump q=\emptyset$.
		Model \OneBotMark of $\mathbf N+(\mathrm{DNE})+(\mathrm{ECQ}^{\top})$ refutes the excluded-middle instance $q\lor\neg q$ when $v_0(q)=\emptyset$, since $\jump q=\jump{\neg q}=\emptyset$. Hence $\mathbf N+(\mathrm{DNE})+(\mathrm{ECQ}^{\top})\subsetneq\mathbf{CQC}$.
		
		\noindent\emph{Incomparability.}\quad
		In one direction, $\vdash_{L^1}\mathcal{H}_1\lor \mathcal{J}_1$.
		By Lemma~\ref{lem:one_point_negations}, \OneIdMark and \OneClMark are models of
		$\mathbf N+(\mathrm{DNE})+(\mathrm{DT}_{\mathrm{An}})$. They respectively give $\jump{\mathcal{H}_1}^{N_{\mathrm{id}}}=\emptyset$ and $\jump{\mathcal{J}_1}^{N_{\mathrm{cl}}}=\emptyset$.
		By \DP\ for that logic, $\nvdash_{\mathbf N+(\mathrm{DNE})+(\mathrm{DT}_{\mathrm{An}})}\mathcal{H}_1\lor \mathcal{J}_1$,
		so $L^1\nsubseteq\mathbf N+(\mathrm{DNE})+(\mathrm{DT}_{\mathrm{An}})$.
		On the other hand, $\mathcal{C}_P$ is an instance of $(\mathrm{DT}_{\mathrm{An}})$.
		However, $\jump{\mathcal{C}_P}\ne X$ in model \BranchMark, which is a model of
		$\mathbf N+(\mathrm{DNE})+(\mathrm{ECQ}^{\top})$. As
		$L^1\subseteq\mathbf N+(\mathrm{DNE})+(\mathrm{ECQ}^{\top})$, we have $\mathcal{C}_P\notin L^1$.
		Finally, $\mathcal{C}_P\in L^1+(\mathrm{DT}_{\mathrm{An}})$ and model \BranchMark gives
		$\mathcal{C}_P\notin\mathbf N+(\mathrm{DNE})+(\mathrm{ECQ}^{\top})$,
		whereas $\mathcal{H}_1$ is an instance of $(\mathrm{ECQ}^{\top})$ and $\nvdash_{L^1+(\mathrm{DT}_{\mathrm{An}})}\mathcal{H}_1$ by the countermodel for the last inclusion in~\eqref{eq:dne_chain_main}.
		Hence $\mathbf N+(\mathrm{DNE})+(\mathrm{ECQ}^{\top})$ and $L^1+(\mathrm{DT}_{\mathrm{An}})$ are incomparable.
	\end{proof}
	
	\begin{proposition}
		\label{prop:new_strict_second_chain}
		The following strict inclusions hold:
		\[
		\mathbf N\subsetneq\mathbf N+(\mathrm{An}^{-})\subsetneq \mathbf N+(\mathrm{An}^{-})+(\mathrm{DT}_{\mathrm{An}})\subsetneq L^{2}_{2}\subsetneq L^{2}\subsetneq \mathbf{MQC}.
		\]
	\end{proposition}
	\begin{proof}
		By the definitions and Lemmas~\ref{lem:dnt_an_equivalence} and~\ref{lem:dt_in_MU}, each logic in the chain is included in the next one.
		We show that each inclusion is strict.
		\begin{enumerate}[label=\textup{(\roman*)},leftmargin=*,itemsep=0.55em]
			\item \emph{$\mathbf N\subsetneq\mathbf N+(\mathrm{An}^{-})$.}
			By Lemma~\ref{lem:one_point_negations}, model \OneIdMark is a model of $\mathbf N$. Since $v_0(q)=\emptyset$, we have $\jump{q}=\jump{\neg q}=\emptyset$, $\jump{q\to\neg q}=X$ and $\jump{\neg(q\to q)}=N_{\mathrm{id}}(X)=X$. Hence $\jump{\neg(q\to q)\to\neg q}=\emptyset$, and therefore $\jump{(q\to\neg q)\to(\neg(q\to q)\to\neg q)}=\emptyset\neq X$. Thus this instance of $(\mathrm{An}^{-})$ does not belong to $\mathbf N$.
			
			\item \emph{$\mathbf N+(\mathrm{An}^{-})\subsetneq \mathbf N+(\mathrm{An}^{-})+(\mathrm{DT}_{\mathrm{An}})$.}
			Since $N_{\bot}$ satisfies $(\mathrm{An}^{-})^I$ as in the proof of Lemma~\ref{lem:one_point_negations}(i), model \BranchMark from the proof of
			Proposition~\ref{prop:dne_branch} is a model of $\mathbf N+(\mathrm{An}^{-})$.
			As computed there, $\jump{\mathcal{C}_P}=\{u_0,u_1\}\ne X$.
			Thus the instance $\mathcal{C}_P$ of $(\mathrm{DT}_{\mathrm{An}})$ does not belong to $\mathbf N+(\mathrm{An}^{-})$.
			
			\item \emph{$\mathbf N+(\mathrm{An}^{-})+(\mathrm{DT}_{\mathrm{An}})\subsetneq L^{2}_{2}$.}
			Consider the model on the topological space $(X,\tau)$ of model \BranchMark with $D=\{d\}$, $v(q)=\emptyset$ and the negation function $N$ defined by
			$N(U)\coloneqq\{u_0\}$ for all $U\in\tau$.
			Since $N$ is constant, it satisfies locality and $(\mathrm{An}^{-})^I$,
			and the model validates $(\mathrm{DT}_{\mathrm{An}})$ since $D$ is a singleton. However,
			$\jump{\mathcal{H}_2}=N(N(X))=\{u_0\}$ and $\jump{\mathcal{H}_1}=\operatorname{Int}((X\setminus\{u_0\})\cup\emptyset)=\{u_1\}$.
			Hence $\jump{\mathcal{H}_2\lor \mathcal{H}_1}=\{u_0,u_1\}\ne X$, and so
			$\mathcal{H}_2\lor \mathcal{H}_1\notin \mathbf N+(\mathrm{An}^{-})+(\mathrm{DT}_{\mathrm{An}})$.
			On the other hand, $\mathcal{H}_2\lor \mathcal{H}_1$ is the instance of $\SecondDisjMath$
			obtained by setting $A=B=C=q$ in
			\hyperref[def:extra_axioms]{Definition~\ref*{def:extra_axioms}},
			so $\mathcal{H}_2\lor \mathcal{H}_1\in L^{2}_{2}$, which yields the desired strict inclusion.
			
			\item \emph{$L^{2}_{2}\subsetneq L^{2}$.}
			By Lemma~\ref{lem:dt_in_MU}, $\mathcal{W}_b$ is provable in both $\mathbf{MQC}$ and $L^{2}_{1}$, and hence $\vdash_{L^{2}}\mathcal{W}_b$.
			Model \TwoBotMark of Theorem~\ref{thm:new_dt_both_failure} is a model of
			$\mathbf N+(\mathrm{An}^{-})+\SecondDisjMath+(\mathrm{DT}_{\mathrm{An}})$, but with $s(b)=\alpha$ it gives $\jump{\mathcal{W}_b}_s=\operatorname{Int}((X\setminus X)\cup\emptyset)=\emptyset$.
			Hence $\mathcal{W}_b\notin L^{2}_{2}$.
			
			\item \emph{$L^{2}\subsetneq \mathbf{MQC}$.}
			By $(\mathrm{DNT})$, $\mathcal{H}_2\in \mathbf{MQC}$. In model
			\OneBotMark of $\mathbf N+(\mathrm{An}^{-})+(\mathrm{Z})+\SecondDisjMath$, we have $\jump{\mathcal{H}_2}=N_{\bot}(N_{\bot}(X))=\emptyset$,
			whence $\mathcal{H}_2\notin L^{2}_{1}$ and
			$\mathcal{H}_2\notin L^{2}$.
		\end{enumerate}
	\end{proof}	
	
	\section{Arithmetical Extensions}\label{sec:arithmetical_extensions}
	
	In this section we study the constructivity properties of the arithmetic over super-$\mathbf N$ predicate logics and compare them with those of the logics. All arithmetical theories considered in this section are formulated in the language $\mathcal L_A^\mathit{PR}$ defined below. We first define the base arithmetic $\mathbf{NA}^\mathit{PR}$.
	
	\begin{definition}[The arithmetic $\mathbf{NA}^\mathit{PR}$]\label{def:napr}
		The language $\mathcal{L}_A^\mathit{PR}$ has the same logical symbols and free and bound variables as $\mathcal L$, but its only predicate symbol is binary equality $=$; in particular, none of the predicate symbols $P_i^n$ of $\mathcal L$ belongs to $\mathcal L_A^\mathit{PR}$. Its nonlogical symbols are the constant $0$ and a function symbol for each primitive recursive function, including the successor $S$, addition $+$ and multiplication $\times$. \emph{Terms} are built from free variables and $0$ by the function symbols, the atomic formulae are the equations $t=u$ between terms, and formulae are formed as in Definition~\ref{def:wff}.
		
		The arithmetic $\mathbf{NA}^\mathit{PR}$ is the theory in $\mathcal{L}_A^\mathit{PR}$ whose axioms are those of $\mathbf N$, where ($\mathrm{Q1}$) and ($\mathrm{Q3}$) are taken in the forms $\forall xA(x)\to A(t)$ and $A(t)\to\exists xA(x)$ for all terms $t$, with $A(t)$ obtained from $A(x)$ by replacing every occurrence of $x$ with $t$,
		together with the following axioms, where $A(a)$ ranges over all formulae in the language $\mathcal{L}_A^\mathit{PR}$:
		\begin{itemize}[leftmargin=4.2em,labelwidth=3.4em,labelsep=0.8em,align=left]
			\item[(Zero)] $\neg(0=S(0))$;
			\item[(Eq)] $\forall x\,(x=x)$ and $\forall x\forall y\,\bigl((x=y\land A(x))\to A(y)\bigr)$;
			\item[(PR)] the defining equations of all primitive recursive functions, including the following equations for addition, multiplication, the predecessor $P$ and truncated subtraction $\dotminus$:
			\[
			\begin{aligned}
				\text{Addition }(+):\quad
				&\forall x\,(x+0=x), &\quad&\forall x\forall y\,\bigl(x+S(y)=S(x+y)\bigr),\\
				\text{Multiplication }(\times):\quad
				&\forall x\,(x\times 0=0), &&\forall x\forall y\,\bigl(x\times S(y)=(x\times y)+x\bigr),\\
				\text{Predecessor }(P):\quad
				&P(0)=0, &&\forall x\,\bigl(P(S(x))=x\bigr),\\
				\text{Truncated subtraction }(\dotminus):\quad
				&\forall x\,(x\dotminus 0=x), &&\forall x\forall y\,\bigl(x\dotminus S(y)=P(x\dotminus y)\bigr).
			\end{aligned}
			\]
			\item[(Ind)] $\bigl(A(0)\land\forall x\,(A(x)\to A(S(x)))\bigr)\to\forall xA(x)$.
		\end{itemize}
		In (Eq), $x$ and $y$ are distinct bound variables not occurring in $A(a)$; in (Ind), $x$ is a bound variable not occurring in $A(a)$.
		For terms $t,u$, write $t<u\coloneqq\bigl(S(t)\dotminus u=0\bigr)$.
		For $n\in\mathbb N$, the \emph{numeral} for $n$ is the closed term $\overline n$ defined by $\overline{0}\coloneqq 0$ and $\overline{n+1}\coloneqq S(\overline{n})$.
		
		An \emph{extension} of $\mathbf{NA}^\mathit{PR}$ is a theory $T$ in $\mathcal{L}_A^\mathit{PR}$ whose axioms include those of $\mathbf{NA}^\mathit{PR}$. We write $\Gamma\vdash_T A$ if there is a deduction of $A$ from $\Gamma$ in the sense of Definition~\ref{def:foundational_axioms} in which the axioms of $T$ may also be introduced by axiom introduction, and $T\vdash A$ or $\vdash_TA$ if $\emptyset\vdash_TA$.
	\end{definition}
	
	The axioms (Eq) imply the symmetry (Sym) $\forall x\forall y\,(x=y\to y=x)$ and the transitivity (Trans) $\forall x\forall y\forall z\,((x=y\land y=z)\to x=z)$ of equality.
	For (Sym), use equality substitution with $A(c)\equiv(c=a)$
	and reflexivity $a=a$; for (Trans), use $A(d)\equiv(a=d)$
	with $a=b$ and $b=c$, and then generalize the free variables.
	This Hilbert-style system is equivalent to the sequent calculus formulation of $\mathbf{NA}^\mathit{PR}$ in~\cite{ichikura_ncl}.
	
	\subsection{Definability of disjunction and collapse results}	
	
	\begin{lemma}
		\label{lem:s0_explosion}
		For every arithmetical formula $A(\vec a)$,
		$\vdash_{\mathbf{NA}^\mathit{PR}}S(0)=0\to A(\vec a)$.
	\end{lemma}
	\begin{proof}
		See \cite[Proposition~3.1]{ichikura_ncl}.
	\end{proof}
	
	\begin{definition}[Sentential disjunction property and numerical existence property]\label{def:nep}
		Let $T$ be an extension of $\mathbf{NA}^\mathit{PR}$.
		\begin{enumerate}[label=\textup{(\roman*)},leftmargin=*]
			\item $T$ has the \emph{sentential disjunction property} (sentential \DP)
			if, for all sentences $A$ and $B$,
			\[
			T\vdash A\lor B \quad\Longrightarrow\quad
			T\vdash A \ \text{or}\ T\vdash B.
			\]
			\item $T$ has the \emph{numerical existence property} (\NEP)
			if, for every sentence $\exists xA(x)$,
			\[
			T\vdash \exists xA(x) \quad\Longrightarrow\quad
			T\vdash A(\overline n) \ \text{for some }n\in\mathbb N.
			\]
			Here $\overline n$ is the numeral for $n$, defined by
			$\overline 0\coloneqq 0$ and $\overline{n+1}\coloneqq S(\overline n)$.
			This property is called \emph{explicit definability for numbers}
			(EDN) in \cite[\S3.5.6]{troelstra1988constructivism}.
		\end{enumerate}
		For arithmetical theories, \DP denotes sentential \DP throughout.
	\end{definition}
	
	\begin{theorem}
		\label{thm:dp_nep_equivalence}
		For arithmetical formulae $A,B$ and $x$ not free in either,
		\[
		\vdash_{\mathbf{NA}^\mathit{PR}}(A\lor B)\leftrightarrow
		\exists x\bigl((x=0\to A)\land(0<x\to B)\bigr).
		\]
	\end{theorem}
	\begin{proof}
		See \cite[Theorem~4.4]{ichikura_ncl}.
	\end{proof}
	
	\begin{corollary}\label{cor:nep_implies_dp}
		If an extension $T$ of $\mathbf{NA}^\mathit{PR}$ has \NEP, then it has \DP.
	\end{corollary}
	\begin{proof}
		Suppose that $T$ has \NEP, and let $A$ and $B$ be sentences such that $T\vdash A\lor B$. Choose a bound variable $x$ not occurring in $A$ or $B$. By Theorem~\ref{thm:dp_nep_equivalence}, $T\vdash\exists x\bigl((x=0\to A)\land(0<x\to B)\bigr)$. Since $T$ has \NEP, there is $n\in\mathbb N$ such that $T\vdash(\overline n=0\to A)\land(0<\overline n\to B)$, whence $T\vdash\overline n=0\to A$ and $T\vdash 0<\overline n\to B$.
		If $n=0$, then $\vdash_{\mathbf{NA}^\mathit{PR}}\overline 0=0$ by (Eq), so $T\vdash A$ by (MP).
		If $n\ge 1$, write $n=k+1$ with $k\in\mathbb N$. Using the defining equations for $P$ and $\dotminus$ in (PR) together with (Eq), we have $\vdash_{\mathbf{NA}^\mathit{PR}}S(0)\dotminus S(0)=P(S(0)\dotminus 0)=P(S(0))=0$, and inductively $\vdash_{\mathbf{NA}^\mathit{PR}}S(0)\dotminus S(\overline{m+1})=P(S(0)\dotminus S(\overline m))=P(0)=0$ for every $m\in\mathbb N$. Thus $\vdash_{\mathbf{NA}^\mathit{PR}}0<\overline{k+1}$, that is, $\vdash_{\mathbf{NA}^\mathit{PR}}0<\overline n$, so $T\vdash B$ by (MP) (cf.~\cite[Chapter~3, \S5, Theorem~5.10]{troelstra1988constructivism}).
	\end{proof}
	
	For extensions of $\mathbf{HA}$, the implication from \NEP to \DP is well known.
	Friedman~\cite{friedman_1975} proved the converse for recursively enumerable extensions of $\mathbf{HA}$.
	
	\begin{definition}[Arithmetic over a super-$\mathbf N$ predicate logic]
		\label{def:ma_pa}
		For a super-$\mathbf N$ predicate logic $L$, let
		$\operatorname{ArInst}(L)$ be the set of formulae in the language $\mathcal L_A^\mathit{PR}$
		obtained from members of $L$ by replacing every predicate symbol
		occurring in a given formula with a formula in $\mathcal L_A^\mathit{PR}$
		of the corresponding arity, using capture-free predicate substitution
		as in Definition~\ref{def:substitution_predicate}. Thus the
		predicate symbols of $\mathcal L$ are eliminated when forming
		arithmetical instances, and no additional predicate symbols are
		introduced into $\mathcal L_A^\mathit{PR}$.
		The \emph{arithmetic over $L$} is $T_L\coloneqq\mathbf{NA}^\mathit{PR}+\operatorname{ArInst}(L)$,
		that is, $\mathbf{NA}^\mathit{PR}$ with all members of $\operatorname{ArInst}(L)$
		as additional axioms. For axiom schemata $\mathsf{Ax}_1,\dots,\mathsf{Ax}_n$,
		$\mathbf{NA}^\mathit{PR}+(\mathsf{Ax}_1)+\cdots+(\mathsf{Ax}_n)$ denotes
		$\mathbf{NA}^\mathit{PR}$ with all instances of $\mathsf{Ax}_1,\dots,\mathsf{Ax}_n$
		in $\mathcal L_A^\mathit{PR}$ as additional axioms. We put
		\[
		\mathbf{MA}^\mathit{PR}\coloneqq\mathbf{NA}^\mathit{PR}+(\mathrm{An}),\qquad
		\mathbf{HA}^\mathit{PR}\coloneqq\mathbf{MA}^\mathit{PR}+(\mathrm{ECQ}),\qquad
		\mathbf{PA}^\mathit{PR}\coloneqq\mathbf{HA}^\mathit{PR}+(\mathrm{LEM}).
		\]
	\end{definition}
	
	\begin{theorem}\label{thm:ma_coincidence}
		$\mathbf{NA}^\mathit{PR}+(\mathrm{An}^{-})=\mathbf{MA}^\mathit{PR}$.
	\end{theorem}
	\begin{proof}
		Apply $(\mathrm{An}^{-})$ with $B\coloneqq(0=S(0))$ and use (Zero): we have $\vdash_{\mathbf{NA}^\mathit{PR}+(\mathrm{An}^{-})}(A\to\neg A)\to(\neg(0=S(0))\to\neg A)$ and $\vdash_{\mathbf{NA}^\mathit{PR}}\neg(0=S(0))$.
		The deduction theorem and (MP) yield $\vdash_{\mathbf{NA}^\mathit{PR}+(\mathrm{An}^{-})}(A\to\neg A)\to\neg A$,
		that is, every instance of $(\mathrm{An})$; whence $\mathbf{MA}^\mathit{PR}\subseteq
		\mathbf{NA}^\mathit{PR}+(\mathrm{An}^{-})$.
		Conversely, $(\mathrm{An})$ and the instance $\neg A\to(\neg B\to\neg A)$
		of ($\mathrm{A1}$) give $\vdash_{\mathbf N+(\mathrm{An})}(A\to\neg A)\to(\neg B\to\neg A)$,
		so $\mathbf{NA}^\mathit{PR}+(\mathrm{An}^{-})\subseteq\mathbf{MA}^\mathit{PR}$.
	\end{proof}
	
	\begin{lemma}\label{lem:ecq_proves_an_minus}
		Over $\mathbf N$, $(\mathrm{ECQ})$ implies $(\mathrm{An}^{-})$.
	\end{lemma}
	\begin{proof}
		Work in $\mathbf N+(\mathrm{ECQ})$ and assume
		$A\to\neg A$ and $\neg B$.
		From $A$ and $A\to\neg A$ we obtain $A\land\neg A$,
		and then $B$ by $(\mathrm{ECQ})$. By the deduction theorem, $A\to\neg A,\ \neg B\ \vdash A\to B$.
		Similarly, from $B$ and $\neg B$ we obtain $B\land\neg B$,
		and then $A$ by $(\mathrm{ECQ})$. Thus $A\to\neg A,\ \neg B\ \vdash B\to A$.
		Hence $A\leftrightarrow B$ is derivable from the two assumptions, and so are $\neg B\to\neg A$, by ($\mathrm{N}$) and (MP), and $\neg A$.
		Discharging the two assumptions proves
		$(A\to\neg A)\to(\neg B\to\neg A)$.
	\end{proof}
	
	\begin{corollary}\label{cor:ha_collapse}
		$\mathbf{NA}^\mathit{PR}+(\mathrm{ECQ})=\mathbf{NA}^\mathit{PR}+(\mathrm{ECQ}^{\top})=\mathbf{HA}^\mathit{PR}$.
	\end{corollary}
	\begin{proof}
		The first equality follows from Lemma~\ref{lem:ecqtop_equivalence}. By Lemma~\ref{lem:ecq_proves_an_minus} and Theorem~\ref{thm:ma_coincidence}, we have $\mathbf{NA}^\mathit{PR}+(\mathrm{ECQ})\supseteq\mathbf{NA}^\mathit{PR}+(\mathrm{An}^{-})=\mathbf{MA}^\mathit{PR}$,
		and hence $\mathbf{NA}^\mathit{PR}+(\mathrm{ECQ})=\mathbf{MA}^\mathit{PR}+(\mathrm{ECQ})=\mathbf{HA}^\mathit{PR}$.
	\end{proof}
	
	\begin{proposition}\label{prop:logicN}
		Over $\mathbf N$, $(A\land\neg A)\to(B\to\neg B)$ is provable.
	\end{proposition}
	\begin{proof}
		Assume $A\land\neg A$ and $B$. By conjunction elimination,
		$A$, $\neg A$, and $B$ are available. Positive conjunction
		axioms give, under these assumptions, $A\leftrightarrow(A\land B)$ and $B\leftrightarrow(A\land B)$.
		Applying ($\mathrm{N}$) to both equivalences gives $\neg A\to\neg(A\land B)$ and $\neg(A\land B)\to\neg B$.
		Consequently $A\land\neg A, B\vdash_{\mathbf N}\neg B$.
	\end{proof}
	
	\begin{theorem}\label{thm:pa_coincidence}
		$\mathbf{NA}^\mathit{PR}+(\mathrm{DNE})=\mathbf{PA}^\mathit{PR}$.
	\end{theorem}
	\begin{proof}
		Put $\mathcal E\coloneqq(S(0)=0)$, and work in
		$T\coloneqq\mathbf{NA}^\mathit{PR}+(\mathrm{DNE})$.
		By the symmetry of $=$, $\vdash_T(0=S(0))\leftrightarrow\mathcal E$, so ($\mathrm{N}$) and the axiom (Zero) yield $\vdash_T\neg\mathcal E$.
		For arbitrary $A,C$, Proposition~\ref{prop:logicN}, with
		$B\coloneqq\neg\mathcal E$, gives $A\land\neg A\vdash_T\neg\mathcal E\to\neg\neg\mathcal E$.
		Hence $A\land\neg A\vdash_T\neg\neg\mathcal E$ by (MP), $A\land\neg A\vdash_T\mathcal E$ by $(\mathrm{DNE})$, and $A\land\neg A\vdash_T C$ by Lemma~\ref{lem:s0_explosion}.
		Thus $\vdash_T(A\land\neg A)\to C$, i.e., $T$ proves every instance of $(\mathrm{ECQ})$,
		and hence $T\supseteq\mathbf{HA}^\mathit{PR}$ by Corollary~\ref{cor:ha_collapse}.
		Moreover, we derive $\neg\neg(A\lor\neg A)$ in $T$ using ($\mathrm{N}$)
		and $(\mathrm{An})$ as follows. Put $D\coloneqq A\lor\neg A$ and assume $\neg D$.
		\begin{enumerate}[label=\textup{(\roman*)},leftmargin=*,itemsep=0.2em]
			\item Under the further assumption $A$, both $A\to D$ and
			$D\to A$ are derivable by the positive axioms. Thus
			$A,\neg D\vdash_T A\leftrightarrow D$, and ($\mathrm{N}$) gives
			$A,\neg D\vdash_T\neg A$. By the deduction theorem, $\neg D\vdash_T A\to\neg A$, and so $\neg D\vdash_T\neg A$ by $(\mathrm{An})$.
			\item Since $\neg A\to D$ is an instance of ($\mathrm{A7}$), we obtain
			$\neg D\vdash_T D$. Consequently, $\neg D\vdash_T D\leftrightarrow\neg D$.
			\item By ($\mathrm{N}$) and (MP), $\neg D\vdash_T\neg D\leftrightarrow\neg\neg D$, and hence $\neg D\vdash_T\neg\neg D$.
			The deduction theorem gives
			$\vdash_T\neg D\to\neg\neg D$, and $(\mathrm{An})$, applied
			to $\neg D$, yields $\vdash_T\neg\neg D$.
		\end{enumerate}
		Finally, $(\mathrm{DNE})$ gives $\vdash_T A\lor\neg A$.
		Therefore $\mathbf{PA}^\mathit{PR}\subseteq T$.
		Conversely, $\mathbf{PA}^\mathit{PR}$ proves $(\mathrm{DNE})$, so
		$T\subseteq\mathbf{PA}^\mathit{PR}$.
	\end{proof}

	\subsection{Numerical slash relation and its preservation}\label{subsec:numerical_slash}
	
	We adapt the numerical slash relation of Troelstra and van Dalen~\cite[Chapter~3, \S5, Definition~5.7, Lemma~5.8 and Theorem~5.9]{troelstra1988constructivism} to the present Hilbert-style systems with primitive negation. Throughout this subsection, $T$ denotes one of $\mathbf{NA}^\mathit{PR}$, $\mathbf{MA}^\mathit{PR}$ and $\mathbf{HA}^\mathit{PR}$.
	
	\begin{definition}[Numerical slash relation]\label{def:arithmetical_slash}
		For $T\in\{\mathbf{NA}^\mathit{PR},\mathbf{MA}^\mathit{PR},\mathbf{HA}^\mathit{PR}\}$
		we define $\mid_T A$ for \emph{sentences} $A$. Let $t$ and $u$ be closed terms,
		and let $B$, $C$, $\forall xB(x)$ and $\exists xB(x)$ be sentences:
		\begin{itemize}
			\item $\mid_T(t=u)\iff \vdash_Tt=u,$
			\item $\mid_T\neg B\iff\vdash_T\neg B,$
			\item $\mid_T(B\land C)\iff \mid_TB\text{ and }\mid_TC,$
			\item $\mid_T(B\lor C)\iff \mid_TB\text{ or }\mid_TC,$
			\item $\mid_T(B\to C)\iff
			\vdash_T(B\to C)\text{ and }(\mid_TB\Longrightarrow\mid_TC),$
			\item $\mid_T\forall xB(x)\iff
			\vdash_T\forall xB(x)\text{ and }
			\forall n\in\mathbb N\;\mid_TB(\overline n),$
			\item $\mid_T\exists xB(x)\iff
			\exists n\in\mathbb N\;\mid_TB(\overline n).$
		\end{itemize}
	\end{definition}
	
	Note that $\overline n$ is a closed term, and so the formulae $B(\overline n)$ in the clauses for quantifiers are all sentences.
	
	\begin{lemma}\label{lem:arithmetical_slash_implies_provability}
		For every sentence $A$, if $\mid_T A$, then $\vdash_T A$.
		For every closed Harrop formula $H$, if $\vdash_T H$, then $\mid_T H$.
	\end{lemma}
	\begin{proof}
		For the first implication, see Troelstra--van Dalen
		\cite[Chapter~3, \S5, Definition~5.7 and the lemma before
		Lemma~5.8, pp.~139--140]{troelstra1988constructivism};
		for the second implication, see
		\cite[Chapter~3, \S5, Proposition~5.16]{troelstra1988constructivism}.
		The primitive-negation clause in Definition~\ref{def:arithmetical_slash}
		requires only provability.
	\end{proof}
	
	For a closed term $t$, let $t^{\mathbb N}$ denote the value of $t$ in the standard model $\mathbb N$.
	
	\begin{lemma}
		\label{lem:slash_term_evaluation}
		Let $\vec t=(t_1,\ldots,t_k)$ be a tuple of closed terms.
		Put $n_j=t_j^{\mathbb N}$ for $1\le j\le k$, and write
		$\vec{\overline n}=(\overline{n_1},\ldots,\overline{n_k})$. Then
		\[
		\vdash_{\mathbf{NA}^\mathit{PR}} t_j=\overline{n_j}
		\qquad (1\le j\le k).
		\]
		For every formula $F(\vec a)$ whose free variables are among the
		distinct variables $a_1,\ldots,a_k$, we also have
		\[
		\mid_T F(\vec t)
		\quad\Longleftrightarrow\quad
		\mid_T F(\vec{\overline n}).
		\]
	\end{lemma}
	\begin{proof}
		By \cite[Chapter~3, \S5, Lemma~5.8]{troelstra1988constructivism},
		we have $\vdash_{\mathbf{HA}^\mathit{PR}}t_j=\overline{n_j}$ for each $j$.
		Since each of these equalities is atomic, the conservativity result
		for positive formulae in \cite[Theorem~3.3]{ichikura_ncl} gives
		$\vdash_{\mathbf{NA}^\mathit{PR}}t_j=\overline{n_j}$.
		The equivalence is proved by induction on the construction of $F$, using the displayed equalities and (Eq) for the provability conditions in Definition~\ref{def:arithmetical_slash}.
	\end{proof}
	
	Note that the full equality-replacement schema (Eq) applies to arbitrary
	formulae, including those containing $\neg$.
	
	\begin{lemma}\label{lem:arith_standard_soundness}
		Every theory $T\in\{\mathbf{NA}^\mathit{PR},\mathbf{MA}^\mathit{PR},\mathbf{HA}^\mathit{PR}\}$ is sound with respect to the standard structure $\mathbb N$ with classical negation. In particular:
		\begin{enumerate}[label=\textup{(\roman*)},leftmargin=*]
			\item for closed terms $t,u$, if $\vdash_Tt=u$, then $t^{\mathbb N}=u^{\mathbb N}$;
			\item for every sentence $C$, we cannot have both $\vdash_TC$ and $\vdash_T\neg C$.
		\end{enumerate}
	\end{lemma}
	\begin{proof}
		Every axiom of $\mathbf{HA}^\mathit{PR}$ is valid in the standard structure $\mathbb N$ with classical negation, and the inference rules preserve validity; since $\mathbf{NA}^\mathit{PR}\subseteq\mathbf{MA}^\mathit{PR}\subseteq\mathbf{HA}^\mathit{PR}$, the same holds for $T$. Items~(i) and~(ii) follow immediately from soundness in $\mathbb N$.
	\end{proof}
	
	\begin{theorem}
		\label{thm:mapr_preservation}
		Let $T$ be one of $\mathbf{NA}^\mathit{PR}$,
		$\mathbf{MA}^\mathit{PR}$, or $\mathbf{HA}^\mathit{PR}$.
		If $\vec a=(a_1,\ldots,a_k)$ lists the free variables of
		$F(\vec a)$ and $\vdash_TF(\vec a)$, then $\mid_TF(\vec{\overline n})$ for every $\vec n\in\mathbb N^k$.
	\end{theorem}
	\begin{proof}
		Fix a deduction $(F_1,\emptyset),\ldots,(F_m,\emptyset)$ of $F(\vec a)$ from $\emptyset$ in $T$, so that $F_m\equiv F(\vec a)$.
		For each $i$, let $\vec a_i$ list the free variables of $F_i$.
		By induction on $i$ we show $\mid_TF_i(\vec{\overline n})$ for every $\vec n\in\mathbb N^{|\vec a_i|}$.
		Since each $F_i$ is provable in $T$, (Gen) and ($\mathrm{Q1}$) give
		$\vdash_TF_i(\vec{\overline n})$ for every tuple $\vec n$;
		this gives the provability conditions in the clauses of Definition~\ref{def:arithmetical_slash}.
		
		Fix a numerical instance of the axiom under consideration.
		
		All axioms other than those involving primitive negation---namely $(\mathrm{N})$, (Zero), $(\mathrm{An})$, and $(\mathrm{ECQ})$---as well as the inference rules are handled as in
		\cite[Chapter~3, \S5, Theorem~5.9]{troelstra1988constructivism},
		with Lemmas~\ref{lem:slash_term_evaluation} and~\ref{lem:arith_standard_soundness}.
		\begin{itemize}[leftmargin=*,itemsep=0.25em]
			\item For $(\mathrm{N})$, let $H\coloneqq(B\leftrightarrow C)\to(\neg B\leftrightarrow\neg C)$.
			Since $H$ is an axiom, $\vdash_T H$. If $\mid_T(B\leftrightarrow C)$, then $\vdash_T(B\leftrightarrow C)$ by Lemma~\ref{lem:arithmetical_slash_implies_provability}, and so $\vdash_T(\neg B\leftrightarrow\neg C)$ by $(\mathrm{N})$ and (MP). Since $\neg B\leftrightarrow\neg C$ is a closed Harrop formula, $\mid_T(\neg B\leftrightarrow\neg C)$ follows by Lemma~\ref{lem:arithmetical_slash_implies_provability}. Hence $\mid_T H$.
			\item For (Zero), $\neg(0=S(0))$ is an axiom of $T$, so $\vdash_T\neg(0=S(0))$, and hence $\mid_T\neg(0=S(0))$ by Definition~\ref{def:arithmetical_slash}.
			\item For $(\mathrm{An})$, let $H\coloneqq(C\to\neg C)\to\neg C$.
			Since $H$ is an axiom, $\vdash_T H$. If
			$\mid_T(C\to\neg C)$, then $\vdash_T(C\to\neg C)$ follows by Lemma~\ref{lem:arithmetical_slash_implies_provability}.
			Applying (MP), we have $\vdash_T\neg C$, which yields $\mid_T\neg C$.
			Thus the clause for $\to$ gives $\mid_TH$.
			\item For $(\mathrm{ECQ})$, let $H\coloneqq(C\land\neg C)\to D$.
			By $(\mathrm{ECQ})$, $\vdash_TH$. If $\mid_T(C\land\neg C)$, then $\vdash_TC$ and $\vdash_T\neg C$ follow by Definition~\ref{def:arithmetical_slash} and Lemma~\ref{lem:arithmetical_slash_implies_provability}.
			By Lemma~\ref{lem:arith_standard_soundness}(ii), both cannot hold.
			Consequently $\mid_T(C\land\neg C)$ does not hold, and the implication
			condition for $H$ holds vacuously. Hence $\mid_TH$.
		\end{itemize}
		Thus the invariant holds at every line, including $F_m\equiv F(\vec a)$.
	\end{proof}
	
	\begin{corollary}
		\label{cor:arith_sentence_preservation}
		For $T\in\{\mathbf{NA}^\mathit{PR},\mathbf{MA}^\mathit{PR},\mathbf{HA}^\mathit{PR}\}$
		and every sentence $A$, if $\vdash_TA$, then $\mid_TA$.
	\end{corollary}
	\begin{proof}
		Apply Theorem~\ref{thm:mapr_preservation} with $k=0$.
	\end{proof}
	
	\begin{corollary}
		\label{cor:mapr_constructivity}
		Each of $\mathbf{NA}^\mathit{PR}$, $\mathbf{MA}^\mathit{PR}$ and
		$\mathbf{HA}^\mathit{PR}$ has \DP\ and \NEP.
	\end{corollary}
	\begin{proof}
		By Corollary~\ref{cor:arith_sentence_preservation}, the
		argument is the same as the \DP/\EP\ proof in
		Corollary~\ref{cor:auxiliary_constructivity}, using the
		numerical witness clause for $\exists$.
	\end{proof}
	
	\begin{proposition}
		\label{thm:papr_failure}
		The arithmetic $\mathbf{PA}^\mathit{PR}$ has neither \DP\ nor \NEP.
	\end{proposition}
	\begin{proof}
		The theory $\mathbf{PA}^\mathit{PR}$ is recursively axiomatizable and consistent.
		By Rosser's incompleteness theorem, there is a closed arithmetical sentence
		$G$ such that neither $G$ nor $\neg G$ is provable in
		$\mathbf{PA}^\mathit{PR}$. Classical excluded middle gives
		$\vdash_{\mathbf{PA}^\mathit{PR}}G\lor\neg G$;
		hence \DP\ fails in $\mathbf{PA}^\mathit{PR}$. Corollary~\ref{cor:nep_implies_dp}
		states that \NEP implies \DP in every extension of
		$\mathbf{NA}^\mathit{PR}$. Therefore \NEP also fails.
	\end{proof}

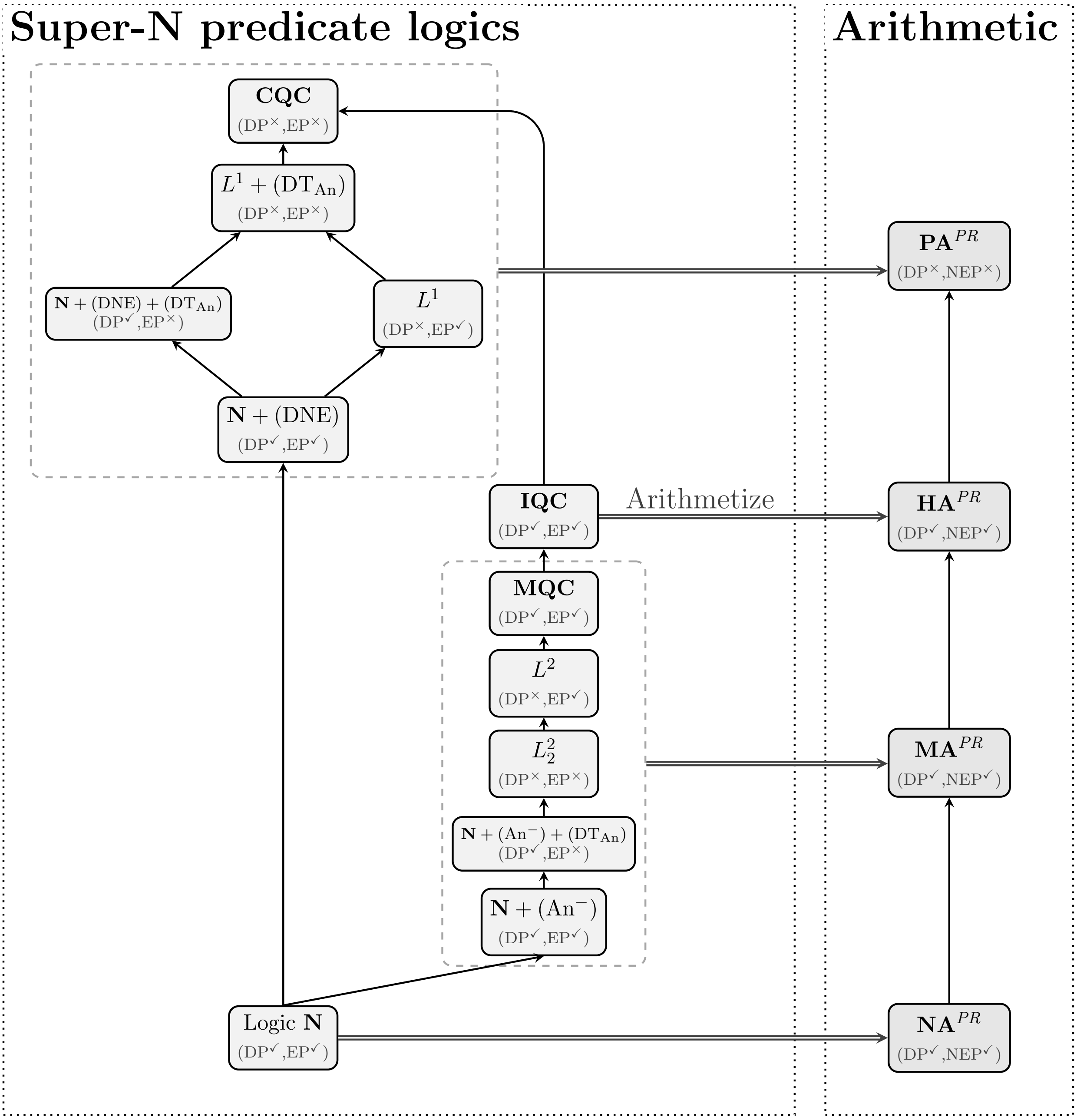
\begin{figure}[p]
		\centering
		\resizebox{0.96\textwidth}{!}{%
			\begin{tikzpicture}[>=stealth,thick,scale=0.85,transform shape,
				logic/.style={draw,rounded corners,fill=gray!10,inner sep=4pt,align=center},
				arithmetic/.style={draw,rounded corners,fill=gray!20,inner sep=4pt,minimum width=2.0cm,align=center}]
				\node[logic] (n) at (5.0,4.0) {Logic $\mathbf N$\\\textcolor{darkgray}{\scriptsize (\HasDP,\HasEP)}};
				\node[logic] (an) at (9.5,6.0) {$\mathbf N+(\mathrm{An}^{-})$\\\textcolor{darkgray}{\scriptsize (\HasDP,\HasEP)}};
				\node[logic,font=\scriptsize] (t2) at (9.5,7.35) {$\mathbf N+(\mathrm{An}^{-})+(\mathrm{DT}_{\mathrm{An}})$\\\textcolor{darkgray}{\scriptsize (\HasDP,\NoEP)}};
				\node[logic] (k) at (9.5,8.73) {$L^{2}_{2}$\\\textcolor{darkgray}{\scriptsize (\NoDP,\NoEP)}};
				\node[logic] (l2) at (9.5,10.12) {$L^{2}$\\\textcolor{darkgray}{\scriptsize (\NoDP,\HasEP)}};
				\node[logic] (mqc) at (9.5,11.5) {$\mathbf{MQC}$\\\textcolor{darkgray}{\scriptsize (\HasDP,\HasEP)}};
				\draw[->] (an)--(t2);
				\draw[->] (t2)--(k);
				\draw[->] (k)--(l2);
				\draw[->] (l2)--(mqc);
				\node[draw=gray!70,dashed,rounded corners,inner sep=4pt,fit=(an)(t2)(k)(l2)(mqc)] (boxMA) {};
				\node[logic] (iqc) at (9.5,13.0) {$\mathbf{IQC}$\\\textcolor{darkgray}{\scriptsize (\HasDP,\HasEP)}};
				\node[logic] (dne) at (5.0,14.5) {$\mathbf N+(\mathrm{DNE})$\\\textcolor{darkgray}{\scriptsize (\HasDP,\HasEP)}};
				\node[logic,font=\scriptsize] (t1) at (2.5,16.5) {$\mathbf N+(\mathrm{DNE})+(\mathrm{DT}_{\mathrm{An}})$\\\textcolor{darkgray}{\scriptsize (\HasDP,\NoEP)}};
				\node[logic] (l1) at (7.5,16.5) {$L^{1}$\\\textcolor{darkgray}{\scriptsize (\NoDP,\HasEP)}};
				\node[logic] (l1dt) at (5.0,18.5) {$L^{1}+(\mathrm{DT}_{\mathrm{An}})$\\\textcolor{darkgray}{\scriptsize (\NoDP,\NoEP)}};
				\draw[->] (dne)--(t1);
				\draw[->] (t1)--(l1dt);
				\draw[->] (dne)--(l1);
				\draw[->] (l1)--(l1dt);
				\node[logic] (cqc) at (5.0,20.0) {$\mathbf{CQC}$\\\textcolor{darkgray}{\scriptsize (\NoDP,\NoEP)}};
				\draw[->] (l1dt.north)--(cqc.south);
				\node[draw=gray!70,dashed,rounded corners,inner sep=6pt,fit=(dne)(t1)(l1)(l1dt)(cqc)] (boxPA_All) {};
				\draw[->] (n.north)--(an.south);
				\draw[->] (n.north)--(dne.south);
				\draw[->] (mqc.north)--(iqc.south);
				\draw[->,rounded corners=15pt] (iqc.north)--(9.5,20)--(cqc.east);
				\coordinate (logicTopLeft) at (0.5,21.5);
				\coordinate (logicBottomRight) at (13.5,3.0);
				\node[draw,dotted,inner sep=8pt,fit=(n)(boxMA)(iqc)(boxPA_All)(logicTopLeft)(logicBottomRight)] (logicbox) {};
				\node[anchor=north west,inner sep=3pt,fill=white,font=\huge\bfseries] at (logicbox.north west) {Super-$\mathbf N$ predicate logics};
				\node[arithmetic] (na) at (16.5,4.0) {$\mathbf{NA}^\mathit{PR}$\\\textcolor{darkgray}{\scriptsize (\HasDP,\HasNEP)}};
				\node[arithmetic] (ma) at (16.5,8.75) {$\mathbf{MA}^\mathit{PR}$\\\textcolor{darkgray}{\scriptsize (\HasDP,\HasNEP)}};
				\node[arithmetic] (ha) at (16.5,13.0) {$\mathbf{HA}^\mathit{PR}$\\\textcolor{darkgray}{\scriptsize (\HasDP,\HasNEP)}};
				\node[arithmetic] (pa) at (16.5,17.5) {$\mathbf{PA}^\mathit{PR}$\\\textcolor{darkgray}{\scriptsize (\NoDP,\NoNEP)}};
				\draw[->] (na)--(ma);
				\draw[->] (ma)--(ha);
				\draw[->] (ha)--(pa);
				\coordinate (arithTop) at (16.5,21.5);
				\coordinate (arithBottom) at (16.5,3.0);
				\node[draw,dotted,inner xsep=26pt,inner ysep=8pt,fit=(pa)(na)(arithTop)(arithBottom)] (arithbox) {};
				\node[anchor=north west,inner sep=3pt,fill=white,font=\huge\bfseries] at (arithbox.north west) {Arithmetic};
				\draw[->,double,>=stealth,color=darkgray] (n.east)--(n.east -| na.west);
				\draw[->,double,>=stealth,color=darkgray] (boxMA.east)--(boxMA.east -| ma.west);
				\draw[->,double,>=stealth,color=darkgray] (iqc.east)--(iqc.east -| ha.west) node[pos=0.35,above,font=\Large] {Arithmetize};
				\draw[->,double,>=stealth,color=darkgray] (boxPA_All.east)--(boxPA_All.east -| pa.west);
			\end{tikzpicture}%
		}
		\caption{Super-$\mathbf N$ predicate logics and their arithmetic.}
		\label{fig:arithmetics_relations}
		\par\smallskip
		\begin{minipage}{0.97\linewidth}\footnotesize
			\textit{Named predicate logics.} The abbreviated labels in the diagram are
			\[
			\begin{aligned}
				L^{1}_{1}&=\mathbf N+(\mathrm{DNE})+(\mathrm{Z})+\FirstDisjMath,\\
				L^{1}&=\bigl(\mathbf N+(\mathrm{DNE})+(\mathrm{ECQ}^{\top})\bigr)\cap L^{1}_{1},\\
				L^{2}_{1}&=\mathbf N+(\mathrm{An}^{-})+(\mathrm{Z})+\SecondDisjMath,\\
				L^{2}_{2}&=\mathbf N+(\mathrm{An}^{-})+\SecondDisjMath+(\mathrm{DT}_{\mathrm{An}}),\\
				L^{2}&=\mathbf{MQC}\cap L^{2}_{1}.
			\end{aligned}
			\]
		\end{minipage}
	\end{figure}

	Figure~\ref{fig:arithmetics_relations} compares predicate logics with their arithmetical extensions.
	Dashed boxes group logics that yield the same arithmetic. Each solid single arrow points from a system to one containing it. Each such inclusion between predicate logics is strict.
	A double arrow connects a logic or a group of logics to the corresponding arithmetic.
	
	In Figure~\ref{fig:arithmetics_relations} and Table~\ref{tab:progress1},
	$\checkmark$ and $\times$ as superscripts mean possession and failure
	of the indicated property. Arithmetical \DP\ and \NEP\ concern sentences.
	
	\begin{table}[htbp]
		\centering
		\caption{Combinations of \DP/\EP and arithmetical \DP/\NEP.}
		\label{tab:progress1}
		\vspace{2mm}
		\begin{tabular}{|c||c|c|c|c|}
			\hline
			& \multicolumn{4}{c|}{\textbf{Arithmetic over the logics}} \\
			\hline
			\textbf{Logics} & (\HasDP, \HasNEP) & (\HasDP, \NoNEP) & \cellcolor{gray!30}(\NoDP, \HasNEP) & (\NoDP, \NoNEP) \\
			\hline
			\hline
			(\HasDP, \HasEP) & $\checkmark$ & ? & \cellcolor{gray!30}$\times$ & $\checkmark$ \\
			\hline
			(\HasDP, \NoEP) & $\checkmark$ & ? & \cellcolor{gray!30}$\times$ & $\checkmark$ \\
			\hline
			(\NoDP, \HasEP) & $\checkmark$ & ? & \cellcolor{gray!30}$\times$ & $\checkmark$ \\
			\hline
			(\NoDP, \NoEP) & $\checkmark$ & ? & \cellcolor{gray!30}$\times$ & $\checkmark$ \\
			\hline
		\end{tabular}
		\par\smallskip
		\begin{minipage}{0.96\linewidth}\footnotesize
			In the row and column headings, a superscript $\checkmark$ or $\times$ indicates
			that the property holds or fails, respectively. In the body of the table,
			$\checkmark$ marks a combination realized by an example, $\times$ an impossible
			combination, and $?$ a combination for which this paper neither gives an example nor proves impossibility.
			The combinations in the shaded column are impossible because \NEP implies sentential \DP in every
			extension of $\mathbf{NA}^\mathit{PR}$ (Corollary~\ref{cor:nep_implies_dp}).
		\end{minipage}
	\end{table}

	Table~\ref{tab:progress1} shows that knowing which of \DP and \EP hold for a super-$\mathbf{N}$ predicate logic $L$ does not determine which of \DP and \NEP hold for its arithmetic $T_L$. Leaving aside the $(\HasDP, \NoNEP)$ combinations marked with a question mark and the impossible $(\NoDP, \HasNEP)$ combinations, we can observe this independence by summarizing the established properties of the specific logical systems and their arithmetical extensions investigated in this paper:
	
	\begin{itemize}
		\item \textbf{Logic (\HasDP,\HasEP) to arithmetic (\HasDP,\HasNEP):}
		The logic $\mathbf{MQC}$ has \DP and \EP by Lemma~\ref{lem:dnt_an_equivalence} and Corollary~\ref{cor:auxiliary_constructivity}, and $\mathbf{IQC}$ is well known to have \DP and \EP (cf.~\cite{kleene,troelstra1988constructivism}); they give respectively
		$\mathbf{MA}^\mathit{PR}$ and $\mathbf{HA}^\mathit{PR}$ (Corollary~\ref{cor:mapr_constructivity}).
		\item \textbf{Logic (\HasDP,\NoEP) to arithmetic (\HasDP,\HasNEP):}
		The logic $\mathbf N+(\mathrm{An}^{-})+(\mathrm{DT}_{\mathrm{An}})$ has the stated logical properties
		(Theorems~\ref{thm:dt_an_dp} and
		\ref{thm:new_dt_both_failure}). By Theorem~\ref{thm:ma_coincidence}, $\mathbf{NA}^\mathit{PR}+(\mathrm{An}^{-})=\mathbf{MA}^\mathit{PR}$.
		Lemma~\ref{lem:dt_in_MU} shows that minimal predicate logic proves every instance of $(\mathrm{DT}_{\mathrm{An}})$. Hence $\mathbf{MA}^\mathit{PR}$ already proves every arithmetical instance, and the arithmetic of this logic is $\mathbf{MA}^\mathit{PR}$.
		\item \textbf{Logic (\NoDP,\HasEP) to arithmetic (\HasDP,\HasNEP):}
		The newly constructed $L^{2}=\mathbf{MQC}\cap L^{2}_{1}$ has \EP\ but not \DP
		(Corollary~\ref{thm:new_intersection_ep} and
		Theorem~\ref{thm:new_intersection_dp_failure}). Since $\mathbf N+(\mathrm{An}^{-})\subseteq L^{2}\subseteq\mathbf{MQC}$ by Proposition~\ref{prop:new_strict_second_chain}, its arithmetic satisfies $\mathbf{NA}^\mathit{PR}+(\mathrm{An}^{-})\subseteq T_{L^{2}}\subseteq\mathbf{MA}^\mathit{PR}$, and therefore $T_{L^{2}}=\mathbf{MA}^\mathit{PR}$ by Theorem~\ref{thm:ma_coincidence}.
		\item \textbf{Logic (\NoDP,\NoEP) to arithmetic (\HasDP,\HasNEP):}
		The logic $L^{2}_{2}=\mathbf N+(\mathrm{An}^{-})+\SecondDisjMath+(\mathrm{DT}_{\mathrm{An}})$ has neither property
		(Theorem~\ref{thm:new_dt_both_failure}). Its additional axioms
		are theorems of minimal logic, so the corresponding arithmetic
		is $\mathbf{MA}^\mathit{PR}$.
		\item \textbf{Extensions of $\mathbf N+(\mathrm{DNE})$ to arithmetic (\NoDP,\NoNEP):}
		The logical systems $\mathbf N+(\mathrm{DNE})$,
		$\mathbf N+(\mathrm{DNE})+(\mathrm{DT}_{\mathrm{An}})$,
		$L^{1}$ and $L^{1}+(\mathrm{DT}_{\mathrm{An}})$
		have the properties
		stated in Sections~\ref{sec:model_theoretic_failures} and
		\ref{sec:proof_theoretic_establishments}. Each of these logics contains $\mathbf N+(\mathrm{DNE})$ and is contained in $\mathbf{CQC}$ by Proposition~\ref{prop:dne_branch}.
		Hence its arithmetic contains $\mathbf{NA}^\mathit{PR}+(\mathrm{DNE})$ and is contained in $\mathbf{PA}^\mathit{PR}$. By Theorem~\ref{thm:pa_coincidence} it equals $\mathbf{PA}^\mathit{PR}$, so it has neither \DP nor \NEP.
	\end{itemize}
	
	As shown by these examples, the pure-predicate \DP/\EP profile
	does not by itself determine the \DP/\NEP profile of the corresponding arithmetic.
	The numerical existence results for $\mathbf{NA}^\mathit{PR}$,
	$\mathbf{MA}^\mathit{PR}$ and $\mathbf{HA}^\mathit{PR}$ use the preservation theorem for the numerical slash relation proved in this section, rather than the
	pure-predicate slash relation.
	
	\section{Concluding remarks}\label{sec:concluding_remarks}
	
	\subsection{Summary of the main results}
	
	Together with the intersection construction, topological countermodels and variants of Kleene's slash relation show that all four combinations of \DP and \EP occur among super-$\mathbf N$ predicate logics below minimal predicate logic, and also among extensions of $\mathbf N$ below classical predicate logic that contain $(\mathrm{DNE})$. In particular, Theorem~\ref{thm:dt_an_dp} establishes \DP for $\mathbf N+(\mathrm{DNE})+(\mathrm{DT}_{\mathrm{An}})$ and $\mathbf N+(\mathrm{An}^{-})+(\mathrm{DT}_{\mathrm{An}})$ by a proof-theoretic slash argument even though \EP fails in both logics; purely proof-theoretic demonstrations of \DP in the absence of \EP are comparatively uncommon. Table~\ref{tab:progress1} shows how differently two logics with the same \DP/\EP behavior can behave when we pass to arithmetic. For example, the logics
	\[
	\mathbf N+(\mathrm{An}^{-})+(\mathrm{DT}_{\mathrm{An}})
	\qquad\text{and}\qquad
	\mathbf N+(\mathrm{DNE})+(\mathrm{DT}_{\mathrm{An}})
	\]
	both have \DP and lack \EP. Their arithmetics are $\mathbf{MA}^\mathit{PR}$ and
	$\mathbf{PA}^\mathit{PR}$, respectively: $\mathbf{MA}^\mathit{PR}$ has both sentential \DP and
	\NEP, whereas $\mathbf{PA}^\mathit{PR}$ has neither.
	
	\subsection{Future directions}
	
	\noindent\textbf{Minimal logics for $\mathbf{MA}^\mathit{PR}$ and $\mathbf{PA}^\mathit{PR}$.}
	Theorems~\ref{thm:ma_coincidence} and~\ref{thm:pa_coincidence} show that
	$\mathbf N+(\mathrm{An}^{-})$ yields $\mathbf{MA}^\mathit{PR}$ and
	$\mathbf N+(\mathrm{DNE})$ yields $\mathbf{PA}^\mathit{PR}$. For each of these two
	arithmetical theories $S$, does the class of super-$\mathbf N$ predicate
	logics $L$ with their arithmetical extensions $T_L$ satisfying $T_L=S$ have a minimal element under inclusion? That is,
	does there exist such an $L$ with $T_K\ne S$ for every super-$\mathbf N$
	predicate logic $K\subsetneq L$?
	
	\medskip
	\noindent\textbf{Friedman's theorem.}
	Friedman~\cite{friedman_1975} proved that every recursively enumerable
	extension of Heyting arithmetic with sentential \DP has \NEP. Does the
	same implication hold for every recursively enumerable extension of
	$\mathbf{MA}^\mathit{PR}$, or more generally of $\mathbf{NA}^\mathit{PR}$?
	
	\medskip
	\noindent\textbf{The question marks in Table~\ref{tab:progress1}.}
	The four question marks in Table~\ref{tab:progress1} concern the question of whether, for each of the four combinations of \DP and \EP, there exists a super-$\mathbf N$ predicate logic $L$ whose arithmetic $T_L$ has sentential \DP but lacks \NEP. For which of the four combinations of \DP and \EP for $L$ can such an example be constructed? A positive answer to the question concerning Friedman's theorem for $\mathbf{NA}^\mathit{PR}$ would rule out all examples for which $T_L$ is recursively enumerable. 
	
	\medskip
	\noindent\textbf{Preservation of constructivity.}
	Among the super-$\mathbf N$ predicate logics $L$ with \DP, for which $L$ does $T_L$ have sentential \DP? Among those with \EP, for which $L$ does $T_L$ have \NEP? Can these two classes be characterized axiomatically or semantically?
	
	\section*{Acknowledgements}
	The author would like to express sincere gratitude to his academic supervisor, Associate Professor Takako Nemoto, for her continuous guidance, encouragement, and valuable comments throughout this research. The author used ChatGPT (OpenAI) to copy-edit the manuscript and assist in identifying related literature.

\end{document}